\documentclass[oneside,preprint,12pt,numbers,sort&compress]{elsarticle}

\usepackage{hyperref}
\usepackage{amssymb}
\usepackage{amsthm}
\usepackage{mathrsfs}
\usepackage{amsmath}
\usepackage{lineno}
\usepackage[text={170mm,240mm},centering]{geometry}

\newtheorem{theorem}{Theorem}[section]
\newtheorem{lemma}[theorem]{Lemma}

\newtheorem{remark}[theorem]{Remark}
\newtheorem{definition}[theorem]{Definition}
\newtheorem{Hypothesis}[theorem]{Hypothesis}

\numberwithin{equation}{section}
\allowdisplaybreaks[4]

\begin{document}
\begin{frontmatter}
\title{Random attractors and upper semicontinuity for the stochastic fractional Nernst-Planck-Navier-Stokes system with multiplicative white noise}

\author[mymainaddress]{Jikang Wang}
\ead{luoluokong@icloud.com}
\address[mymainaddress]{School of Mathematical Sciences, University of Jinan, Jinan 250022, P.R. China}

\author[mymainaddress]{Hui Liu\corref{mycorrespondingauthor}}
\cortext[mycorrespondingauthor]{Corresponding author}
\ead{ss\_liuhui@ujn.edu.cn}

\author[mymainaddress1]{Rong Rong}
\ead{rongrongstudy@163.com}
\address[mymainaddress1]{School of Mathematics and Statistics, Xiamen University of Technology, Xiamen 361024, P.R. China}

\author[mymainaddress2]{Dong Su}
\ead{dsu224466@163.com}
\address[mymainaddress2]{School of Mathematics, Nanjing Audit University, Nanjing 211815, P.R.  China}

\begin{abstract}
In this paper, we consider the 3D stochastic fractional Nernst-Planck-Navier-Stokes system driven by multiplicative white noise on the periodic domain. We first establish the global well-posedness of solutions for $\alpha\geq\frac54$. Then, by deriving several uniform estimates and constructing random absorbing sets, we prove the existence of random attractors in $H^1\times H^1\times H^1$. Furthermore, the results are extended to higher-order Sobolev spaces $H^s\times H^s\times H^s$ for $s>1$. Finally, we establish the upper semicontinuity of the random attractors in $H^s$ as the noise intensity approaches zero.
\end{abstract}
\begin{keyword}Nernst-Planck-Navier-Stokes system, stochastic attractor, upper semicontinuity.
\MSC[2020] 35B41, 35Q35, 35R60, 35R11.
\end{keyword}
\end{frontmatter}

\section{Introduction}
In this paper, we will consider the following 3D stochastic fractional Nernst-Planck-Navier-Stokes system:
\begin{align}\label{eq:stochastic-system}
\begin{cases}
    \partial_t u + \nu(-\Delta)^{\alpha} u + (u\cdot \nabla) u + \nabla p = -\rho \nabla \Phi + f + \varepsilon u\circ \frac{dW(t)}{dt},\\
    \nabla \cdot u = 0,\\
    \rho = c_1 - c_2,\\
    -\epsilon\Delta \Phi = \rho,\\
    \partial_t c_1 + (u\cdot \nabla) c_1 = \Delta c_1 + \nabla\cdot (c_1 \nabla \Phi),\\
    \partial_t c_2 + (u\cdot \nabla) c_2 = \Delta c_2 - \nabla\cdot (c_2 \nabla \Phi),
\end{cases}
\end{align}
in $\mathbb{T}^{3}=[-\pi,\pi]^{3}$, where $u=u(x,t)$ is the velocity, $p$ is the scalar pressure, $f(x)$ denotes the body force which is smooth and divergence-free. $c_1$ and $c_2$ are the concentrations of ionic species, $\Phi$ is the electric potential, $\rho$ is the charge density, $\nu$ and $\epsilon$ are the kinematic viscosity and a quantity proportional to the square of the length of Debye, respectively. Fractional dissipation exponent $\alpha>0$. $\varepsilon > 0$ represents the noise intensity, $\circ$ means that the stochastic integral is understood in the sense of Stratonovich and $W(\cdot)$ is the two-sided Wiener
process on the probability space $(\Omega,\mathcal{F},P)$, where $\Omega=\{ w\in C(\mathbb{R},\mathbb{R}):w(0)=0 \}$, $\mathcal{F}$ is the Borel sigma-algebra, $P$ is a Wiener measure.

Throughout this paper, we assume that the initial concentrations $c_1(x,0)$ and $c_2(x,0)$ are nonnegative and have equal spatial averages. For simplicity, we set $\epsilon = \nu = 1$. In addition, we identify $w(t)$ with $W(t)$,
\[
    W(t) = W(t,w) = w(t), \quad t\in \mathbb{R}.
\]

In the absence of stochastic perturbations, the case
$\alpha=1$ corresponds to the classical
Nernst-Planck-Navier-Stokes (NPNS) system
\cite{Rubinstein1990book}, which describes the interaction
between ionic transport, electrostatic forces and fluid
motion. Electrodiffusion models of this type arise in
various physical and biological problems, such as
ionic transport in neuronal structures
\cite{Qian1989bc}, carrier transport in semiconductors
\cite{Gajewski1986jmaa}, and the deformation of
electrolyte droplets \cite{Ryham2007dcdsb}. The mathematical analysis of the NPNS system has received considerable attention over the past decades.
An early local well-posedness result for smooth initial
data was established by Jerome \cite{Jerome2002ttsp}.
Subsequently, Schmuck \cite{Schmuck2009m3as} investigated
the existence and uniqueness of weak solutions under
suitable assumptions. In two-dimensional bounded domains,
Constantin and Ignatova \cite{Constantin2019arma}
established global existence and stability results
under blocking and selective boundary conditions.
In three dimensions, global regularity has been further
investigated under small perturbations of steady states
and suitable regularity assumptions on the fluid velocity;
see \cite{Constantin2021arma,Constantin2022pafa,Lee2023non}.
Besides well-posedness, the asymptotic behavior of
solutions is another important issue.
For the periodic NPNS system, Abdo and Ignatova
\cite{Abdo2021non,Abdo2024jde} studied the long-time
dynamics of solutions, including the existence of
finite-dimensional attractors and exponential
convergence towards steady states.

For fractional NPNS systems, Cai et al.
\cite{Cai2024aims} established the global existence
and uniqueness of classical solutions in
$\mathbb{R}^{3}$ for sufficiently small initial data.
Although deterministic models have provided a
mathematical description of electrodiffusion in
fluids, random perturbations are often present
in practical situations due to external disturbances,
turbulent fluctuations and uncertainties in fluid
motion. To account for these effects, stochastic
forcing has been incorporated into various fluid
models, particularly the Navier-Stokes equations,
which have been extensively investigated in the
literature; see
\cite{Mikulevicius2004sima,Rockner2009ptrf,
Dong2017jfa,Bianchi2020mjm,Flandoli2021ptrf,
Hofmanova2024jems,Luo2025jdde}
and the references therein.
Among different types of stochastic perturbations,
multiplicative noise is of particular interest
due to its dependence on the state of the system.
Considerable attention has been devoted to the
well-posedness, regularity and long-time dynamics
of stochastic evolution equations driven by
multiplicative noise; see
\cite{Mohammed2010jfa,Rockner2014spa,Li2019cpaa,
Dong2020jmaa,Dong2023sima}.

The theory of random dynamical systems (RDS)
provides a mathematical framework for investigating
the asymptotic behavior of stochastic partial
differential equations (SPDEs).
A random attractor, as a generalization of the
deterministic global attractor, is a compact
invariant random set that characterizes the
long-time dynamics of solutions in the pullback
sense. Following the foundational works of
Crauel and Flandoli \cite{Crauel1994ptrf}
and Crauel et al. \cite{Crauel1997jdde},
the theory of attractors has been extensively developed
for various stochastic and nonautonomous evolution
equations; see
\cite{Bates2009jde,Cui2016jaac,Gess2020jde,
Cui2024ma,Cui2024siads,Yang2026amo}
and the references therein.
Flandoli and Schmalfuss \cite{Flandoli1996ssr}
studied the random attractor problem for the
three-dimensional stochastic Navier-Stokes
equations with multiplicative white noise.
Liu and Gao \cite{Liu2018cms} investigated
the ergodicity and long-time dynamics of
the three-dimensional stochastic Navier-Stokes
equations with damping and established
the existence of random attractors under
suitable conditions.
For stochastic reaction-diffusion equations,
Wang \cite{Wang2014sd} proved the existence
and uniqueness of tempered random attractors
and their upper semicontinuity as the noise
intensity tends to zero.
Related results for stochastic wave equations
and fractional stochastic reaction-diffusion
equations can be found in
\cite{Wang2014dcds,Wang2017na}.

Besides the existence of random attractors,
their regularity in stronger Sobolev topologies
is another important issue.
Guo et al. \cite{Guo2014amm} established
the existence of $H^2$-regularity random
attractors for stochastic non-Newtonian fluids
driven by multiplicative noise.
Zhu and Zhu \cite{Zhu2017jdde} investigated
the existence and upper semicontinuity of
random attractors for the stochastic
quasi-geostrophic equation.
More recently, Liu et al. \cite{Liu2025arxiv}
studied the three-dimensional fractional
Navier-Stokes equations driven by additive
white noise and established the existence
of tempered $(H,H^{\frac52})$-random
attractors with finite fractal dimension.
Under further regularity assumptions on
the external forces and noise coefficients,
these results were extended to
$(H,H^k)$-random attractors for
$k\geq\frac52$.
Furthermore, the stability of random attractors
under small stochastic perturbations was
investigated by Caraballo et al.
\cite{Caraballo1998cpde}, who established
the upper semicontinuity of random attractors
under appropriate assumptions.

Compared with the extensive literature on
deterministic NPNS systems and stochastic fluid
equations, relatively few results are available
for stochastic NPNS systems.
Abdo et al. \cite{Abdo2023arxiv} investigated
the two-dimensional stochastic NPNS system
driven by additive noise and established
global well-posedness and ergodicity results.
For the stochastic NPNS system with transport
noise acting on both the fluid velocity and
ionic concentrations, Lin et al. \cite{Lin2025spa}
proved global well-posedness and demonstrated
the phenomenon of enhanced dissipation.
More recently, Wu and Yue \cite{Yue26sd}
considered the two-dimensional periodic NPNS
system driven by multiplicative white noise
and established the existence and upper
semicontinuity of random attractors.

Despite these developments, the long-time
dynamics of three-dimensional stochastic NPNS
systems with fractional dissipation remain
less understood. In particular, the existence
and regularity of random attractors in higher-order
Sobolev spaces, as well as their stability under
vanishing stochastic perturbations, deserve
further investigation.

Motivated by the above developments, we investigate
the long-time dynamics of the three-dimensional
stochastic fractional NPNS system on $\mathbb T^3$,
with an external body force and multiplicative
white noise acting on the fluid velocity.

Compared with the two-dimensional case, the
three-dimensional nonlinear interactions make
it more difficult to establish the required
higher-order energy estimates. Moreover, the
presence of random coefficients after the
pathwise transformation introduces additional
difficulties in deriving pullback estimates
and establishing the convergence of solutions
as the noise intensity approaches zero.

The main objectives and contributions of this
paper are summarized as follows.

\begin{itemize}

\item \textbf{Global well-posedness.}
By exploiting the fractional dissipation with
$\alpha\geq\frac54$ and establishing appropriate
estimates for the nonlinear coupling terms,
we prove the global existence, uniqueness and
continuous dependence of solutions, and further
construct the corresponding random dynamical system.

\item \textbf{Random absorbing sets and pullback
asymptotic compactness.}
By combining hierarchical energy estimates with
the uniform Gronwall lemma, we overcome the
difficulties arising from the interaction between
the fluid velocity and ionic concentrations,
as well as the random coefficients in the
transformed system, and establish the required
pullback boundedness and asymptotic compactness.

\item \textbf{Existence and regularity of random
attractors.}
Based on the pullback estimates and compact
Sobolev embeddings, we establish the existence
of random attractors in $H^1\times H^1\times H^1$.
By further deriving higher-order uniform
estimates, we extend the results to
$H^s\times H^s\times H^s$ for $s>1$.

\item \textbf{Upper semicontinuity of random attractors.}
Through a quantitative comparison between the
solutions of the stochastic and deterministic
systems, together with uniform pullback estimates,
we establish the upper semicontinuity of random
attractors in higher-order Sobolev spaces as
the intensity of the stochastic perturbation
approaches zero.

\end{itemize}

The rest of this paper is organized as follows. In Section 2, we introduce some function spaces and inequalities used throughout the paper. Section 3 presents the basic setting of random dynamical systems and the pathwise transformation. In Section 4, we establish the well-posedness and continuous dependence of solutions. In Section 5, we derive uniform estimates and study the existence and regularity of random attractors. Finally, Section 6 is devoted to the upper semicontinuity of random attractors in higher-order Sobolev spaces.

\section{Preliminaries}
First, we introduce some standard notation (see \cite{Robinson16book, Temam88book}): let $L^p = L^p(\mathbb{T}^{3}) \ (1\leq p\leq \infty)$ be the classical Lebesgue space with norm $\| \cdot \|_{L^p}$, for $\varphi\in L^2(\mathbb{T}^{3})$ and $k\in \mathbb{Z}^{3}$, the Fourier coefficient $\widehat{\varphi}(k)$ of $\varphi$ is defined as
\[
\widehat{\varphi}(k) = \frac{1}{(2\pi)^3} \int_{\mathbb{T}^{3}} \varphi(x) e^{-ik\cdot x}d x.
\]

Let $\Lambda = (-\Delta)^{\frac{1}{2}}$, for $s\in \mathbb{R}$, the fractional Laplacian $\Lambda^s$ in this context can be defined as
\[
\Lambda^s \varphi(x) := \sum_{k\in \mathbb{Z}^3\backslash \{ 0 \}}|k|^s \widehat{\varphi}(k)e^{ik\cdot x},
\] and let $H^s = H^s(\mathbb{T}^3)$ be the usual Hilbert space. Meanwhile, we have
\[
H = \{ u\in L^2(\mathbb{T}^3):\nabla\cdot u = 0, \int_{\mathbb{T}^3} u dx = 0\},
\]
Leray-Hopf projector is denoted by $\mathbb{P}:L^2(\mathbb{T}^{3})\to H$. Let $V=H^1(\mathbb{T}^3)\cap H$. The trilinear form
$b(\cdot,\cdot,\cdot)$ is defined by
\[
b(u,v,w)=\left((u\cdot\nabla)v,w\right)
=\int_{\mathbb{T}^3}(u\cdot\nabla)v\cdot w\,dx,
\quad \forall\,u,v,w\in V.
\]

In periodic space, the operator $\Lambda$ has orthonormal bases consisting of eigenvectors $\{ e_j \}_{j=1}^{\infty}$ which corresponds to eigenvalues $\lambda_j$ such that $\lambda_j \to \infty$ as $j\to \infty$ and
\[
    0 < \lambda_1 = 1\leq \lambda_2\leq \lambda_3\leq \cdots.
\]
Since the first eigenvalue of the operator $\Lambda$ is 1, we will use the following Poincar\'e inequality
\[
  \| \Lambda^{s_1}\varphi \|_{L^2}^2 \leq \| \Lambda^{s_2}\varphi \|_{L^2}^2,
\] holds for all $\varphi \in H^{s_2}$ with $s_1\leq s_2$.

\section{The Basic Set-up}

Let $X$ be a Banach space equipped with Borel $\sigma$-algebra, and let
$(\Omega,\mathcal{F},P)$ be a probability space. Suppose that a family of mappings $\{\theta_t\}_{t\in\mathbb{R}}$ with $\theta_t:\Omega\to\Omega$ satisfies: $\theta_t$ is measurable for every $t\in\mathbb{R}$, $\theta_0 = \mathrm{id}$ on $\Omega$, $\theta_{t+s} = \theta_t \theta_s$ for all $t,s\in\mathbb{R}$.
Then the quadruple $(\Omega,\mathcal{F},P,\{\theta_t\}_{t\in\mathbb{R}})$ is called a metric dynamical system.

\begin{definition}(\cite[Definition~2.1]{Crauel1994ptrf})\label{def:3.1}
A measurable mapping
\[
\varphi: \mathbb{R}^+ \times \Omega \times X \to X, \quad (t, \omega, x) \mapsto \varphi(t, \omega, x),
\]
is referred to as a continuous RDS on \(X\) defined over a metric dynamical system \((\Omega, \mathcal{F}, P, \{\theta_t\}_{t\in\mathbb{R}})\), provided that for \(P\)-a.e. \(\omega \in \Omega\), the following properties are satisfied:
\begin{itemize}
    \item[(i)] \(\varphi(0, \omega)\) acts as the identity operator on \(X\);
    \item[(ii)] the cocycle property holds: \(\varphi(t + s, \omega) = \varphi(t, \theta_s\omega)\varphi(s, \omega)\) for all \(t, s \in \mathbb{R}^+\);
    \item[(iii)] the mapping \(\varphi(t, \omega) : X \to X\) is continuous.
\end{itemize}
\end{definition}

\begin{definition}({\cite[Definition~3.3]{Crauel1994ptrf}})
Suppose \(\mathscr{A}(\omega)\) and \(B\) are random sets. We say that \(\mathscr{A}(\omega)\) attracts \(B\) provided that \(P\)-almost surely,
\[
\lim_{t\to+\infty} \mathrm{dist}(\varphi(t, \theta_{-t}\omega)B, \mathscr{A}(\omega)) = 0.
\]
In this context, \(\mathrm{dist}(\cdot, \cdot)\) represents the Hausdorff semi-distance defined by
\[
\mathrm{dist}(A, B) = \sup_{a\in A} \inf_{b\in B} d(a, b),
\]
where \(A\) and \(B\) are nonempty subsets of \(X\) in a metric space \((X, d)\). One can interpret the Hausdorff semi-distance between \(A\) and \(B\) as the smallest value such that the closed neighborhood of \(B\) contains \(A\).
\end{definition}

\begin{definition}({\cite[Definition~3.5]{Crauel1994ptrf}})
Given random sets \(\mathscr{A}(\omega)\) and \(B\), if for \(P\)-a.e. \(\omega \in \Omega\) there is a time \(t_B(\omega)\) satisfying that for all \(t \ge t_B(\omega)\),
\[
\varphi(t, \theta_{-t}\omega)B \subset \mathscr{A}(\omega),
\]
then \(\mathscr{A}(\omega)\) is said to absorb \(B\).
\end{definition}

\begin{definition}({\cite[Definition~3.9]{Crauel1994ptrf}})
A random set \(\mathscr{A}(\omega)\) is called a random attractor of the RDS \(\varphi\) if the following hold:
\begin{itemize}
    \item[(i)] \(\mathscr{A}(\omega)\) is a random compact set;
    \item[(ii)] \(\mathscr{A}(\omega)\) is invariant;
    \item[(iii)] \(\mathscr{A}(\omega)\) attracts any bounded deterministic set \(B \subset X\).
\end{itemize}
\end{definition}

\begin{theorem}({\cite[Theorem~3.11]{Crauel1994ptrf}})\label{thm:compact-absorbing-set}
\textit{Provided that a random compact set exists which absorbs any bounded set \(B \subset X\), the RDS is guaranteed to possess a random attractor \(\mathcal{A}(\omega)\),}
\[
\mathcal{A}(\omega) = \overline{\bigcup_{B \subset X} \Lambda_B(\omega)},
\]
\textit{where \(\Lambda_B(\omega) = \bigcap_{s \ge 0} \overline{\bigcup_{t \ge s} \varphi(t, \theta_{-t}\omega)B}\) denotes the omega-limit set associated with \(B\).}
\end{theorem}

Applying the Leray projector $\mathbb{P}$ onto the first equation in \eqref{eq:stochastic-system} derives

\[
    \partial_t u + \Lambda^{2\alpha} u + B(u,u) = -\mathbb{P}\rho \nabla \Phi + f + \varepsilon u\circ \frac{dW(t)}{dt}
\]
where $f=\mathbb{P}f, B(u,u):=\mathbb{P}(u\cdot \nabla)u$.

Finally, we construct the random dynamical system associated with
\eqref{eq:stochastic-system}. For $\omega\in\Omega$ and $t\in\mathbb{R}$, define
the family $\{\theta_t\}_{t\in\mathbb{R}}$ by
\[
    \theta_t\omega(\cdot)=\omega(\cdot+t)-\omega(t).
\]
Then $(\Omega,\mathcal{F},P,\{\theta_t\}_{t\in\mathbb{R}})$ forms a metric
dynamical system. In addition, there exists a $\theta_t$-invariant subset
$\tilde{\Omega}\subset\Omega$ of full $P$ measure such that, for every $\omega\in\tilde{\Omega}$,
\[
    \frac{w(t)}{t}\to 0 \quad \text{as } t\to \pm\infty .
\]
For simplicity, we do not distinguish between $\Omega$ and $\tilde{\Omega}$ in
what follows.

For $t\in\mathbb{R}$ and $\omega\in\Omega$, define the stochastic process
\[
    z = z(t,w)=e^{-\varepsilon w(t)}.
\]
It is straightforward to verify that $z$ satisfies the stochastic differential
equation
\[
    dz=-\varepsilon z\circ dW,
\] and for each $w\in \tilde{\Omega}, z$ is continuous in $t$, see in \cite{Arnold1998book}.

Let $v^{\varepsilon} = zu$, thus \eqref{eq:stochastic-system} can be transformed into the new system:
\begin{align}\label{eq:real-system}
\begin{cases}
    \partial_t v^{\varepsilon} + \Lambda^{2\alpha}v^{\varepsilon} + z^{-1}B(v^{\varepsilon},v^{\varepsilon}) = -z\mathbb{P}\rho \nabla \Phi + zf,\\
    \nabla \cdot v^{\varepsilon} = 0,\\
    \rho = c_1 - c_2,\\
    -\Delta \Phi = \rho,\\
    \partial_t c_1 + z^{-1}(v^{\varepsilon}\cdot \nabla) c_1 = \Delta c_1 + \nabla\cdot (c_1 \nabla \Phi),\\
    \partial_t c_2 + z^{-1}(v^{\varepsilon}\cdot \nabla) c_2 = \Delta c_2 - \nabla\cdot (c_2 \nabla \Phi).
\end{cases}
\end{align}
And let $\sigma=c_1+c_2$, system \eqref{eq:real-system} can be rewritten as follows:
\begin{align}\label{eq:rp-system}
\begin{cases}
    \partial_t v^{\varepsilon} + \Lambda^{2\alpha}v^{\varepsilon} + z^{-1}B(v^{\varepsilon},v^{\varepsilon}) = -z\mathbb{P}\rho \nabla \Phi + zf,\\
    \nabla \cdot v^{\varepsilon} = 0,\\
    \rho = c_1 - c_2,\\
    -\Delta \Phi = \rho,\\
    \partial_t \rho + z^{-1}(v^{\varepsilon}\cdot \nabla) \rho = \Delta \rho + \nabla\cdot (\sigma \nabla \Phi),\\
    \partial_t \sigma + z^{-1}(v^{\varepsilon}\cdot \nabla) \sigma = \Delta \sigma + \nabla\cdot (\rho \nabla \Phi).
\end{cases}
\end{align}

\section{Well-posedness of Solutions}
In this section, we establish the global well-posedness of solutions to system \eqref{eq:real-system}, including existence, uniqueness, and continuous dependence on initial data, under suitable restrictions on the fractional dissipation exponent.

We begin with a local existence-uniqueness theorem for the stochastic NPNS system.
\begin{theorem}\label{thm:4.1}
    Let $(v^{\varepsilon}(0),c_1(0),c_2(0))\in H^1\times L^2\times L^2$, with divergence-free initial velocity and equal concentration means, and $\alpha \ge 2$. Then there exists a time $T_0$ depending on $\|\Lambda v^{\varepsilon}(0)\|_{L^2}, \| c_1(0) \|_{L^2}$ and $\| c_2(0) \|_{L^2}$ and the bounds for $z$ and $z^{-1}$ on a fixed compact time interval such that system \eqref{eq:real-system} has a unique solution satisfying $v^{\varepsilon}\in L^\infty(0,T_0;H^1)\cap L^2(0,T_0;H^{1+\alpha})$ and $c_1,c_2\in L^{\infty}(0,T_0;L^2)\cap L^2(0,T_0;H^1)$ on $[0,T_0]$.
\end{theorem}
\begin{proof}
Taking the inner product of the first equation in \eqref{eq:rp-system} with $-\Delta v^{\varepsilon}$, we have
\begin{equation}\label{eq:3.1}
    \begin{aligned}
        \frac{1}{2}&\frac{d}{dt}\|\nabla v^{\varepsilon}\|_{L^2}^{2} + \|\Lambda^{1+\alpha}v^{\varepsilon}\|_{L^2}^{2}\\
        &= z^{-1}\int_{\mathbb{T}^{3}} (v^{\varepsilon}\cdot \nabla)v^{\varepsilon}\cdot \Delta v^{\varepsilon}dx + z\int_{\mathbb{T}^{3}} \rho \nabla \Phi \cdot \Delta v^{\varepsilon}dx - z\int_{\mathbb{T}^{3}} f(x)\cdot \Delta v^{\varepsilon}dx\\
        &:= F_1 + F_2 + F_3.
    \end{aligned}
\end{equation}

By H\"older, Gagliardo-Nirenberg and Young inequalities, with $\alpha\geq 1$ we derive that
\begin{equation}\label{eq:F1}
  \begin{aligned}
    F_1%
    &\leq z^{-1}\| \nabla v^{\varepsilon} \|_{L^{3}}^{3}\\
    &\leq Cz^{-1}\| \nabla v^{\varepsilon} \|_{L^2}^{\frac{3(2\alpha-1)}{2\alpha}} \| \Lambda^{1+\alpha}v^{\varepsilon} \|_{L^2}^{\frac{3}{2\alpha}}\\
    &\leq \frac{1}{4}\| \Lambda^{1+\alpha}v^{\varepsilon} \|_{L^2}^2 + Cz^{\frac{4\alpha}{3- 4\alpha}}\| \nabla v^{\varepsilon} \|_{L^2}^{\frac{6(2\alpha-1)}{4\alpha-3}}.
  \end{aligned}
\end{equation}

By H\"older, Sobolev embedding, Poincar\'e and Young inequalities, with $\alpha\geq 1$ we can obtain
\begin{equation}\label{eq:F2}
  \begin{aligned}
    F_2 + F_3%
    &\leq z\| \rho \|_{L^2} \| \nabla \Phi \|_{L^{\infty}} \| \Delta v^{\varepsilon}\|_{L^2} + z\| f \|_{L^{2}} \| \Delta v^{\varepsilon}\|_{L^{2}}\\
    &\leq Cz\| \rho \|_{L^2} \| \rho \|_{L^4} \| \Delta v^{\varepsilon}\|_{L^2} + z\| f \|_{L^{2}} \| \Delta v^{\varepsilon}\|_{L^{2}}\\
    &\leq Cz \| \rho \|_{L^2}^{\frac{5}{4}} \| \nabla\rho \|_{L^2}^{\frac{3}{4}} \| \Lambda^{1+\alpha} v^{\varepsilon} \|_{L^2} + z\| f \|_{L^{2}} \| \Lambda^{1+\alpha} v^{\varepsilon} \|_{L^{2}}\\
    &\leq \frac{1}{4}\| \Lambda^{1+\alpha}v^{\varepsilon} \|_{L^2}^{2} + \frac{1}{8}\| \nabla\rho \|_{L^2}^{2} + Cz^8\| \rho \|_{L^2}^{10} + C_f + z^4.
  \end{aligned}
\end{equation}

Since $\frac{6(2\alpha-1)}{4\alpha-3} = 3 + \frac{3}{4\alpha-3} \leq 6$ when $\alpha \geq 1$, we have the estimate
\begin{equation}\label{eq:4.4}
  \begin{aligned}
  \frac{d}{dt}&\|\nabla v^\varepsilon\|_{L^2}^2
  +\|\Lambda^{1+\alpha}v^\varepsilon\|_{L^2}^2\\
  &\leq \frac14\|\nabla\rho\|_{L^2}^2
  +Cz^8\|\rho\|_{L^2}^{10}
  +Cz^{\frac{4\alpha}{3-4\alpha}}
  \|\nabla v^\varepsilon\|_{L^2}^{\frac{6(2\alpha-1)}{4\alpha-3}}
  +C_f+z^4\\
  &\leq \frac14\|\nabla\rho\|_{L^2}^2
  +Cz^8\|\rho\|_{L^2}^{10}
  +\|\nabla v^\varepsilon\|_{L^2}^8
  +Cz^{-\frac{16\alpha}{10\alpha-9}}
  +C_f+z^4\\
  &\leq \frac14\|\nabla\rho\|_{L^2}^2
  +\|\nabla v^\varepsilon\|_{L^2}^8
  +C\|\rho\|_{L^2}^{20}
  +z^4+z^{16}+z^{-16}+C_f.
  \end{aligned}
\end{equation}

Then, taking the inner product of the last two equations in system \eqref{eq:rp-system} with $\rho$ and $\sigma$ respectively, adding them up, using $\nabla\cdot u=0$ we have
\begin{equation}\label{eq:4.6}
  \begin{aligned}
    \frac{1}{2}&\frac{d}{dt}(\| \sigma \|_{L^2}^2 + \| \rho \|_{L^2}^2) + \| \nabla\sigma \|_{L^2}^2 + \| \nabla\rho \|_{L^2}^2\\
    &= \int_{\mathbb{T}^{3}} \nabla\cdot (\rho \nabla \Phi) \sigma dx + \int_{\mathbb{T}^{3}} \nabla\cdot (\sigma \nabla \Phi) \rho dx\\
    &=\int_{\mathbb{T}^{3}} \nabla \rho \cdot \nabla \Phi \sigma dx + \int_{\mathbb{T}^3} \rho \Delta \Phi \sigma dx - \int_{\mathbb{T}^{3}} \sigma \nabla \Phi \cdot \nabla \rho dx\\
    &= \int_{\mathbb{T}^{3}} \rho \Delta \Phi \sigma dx.
  \end{aligned}
\end{equation}

By H\"older, Sobolev embedding and Young inequalities one has
\begin{equation}\label{eq:4.7}
  \begin{aligned}
    \int_{\mathbb{T}^{3}} \rho \Delta \Phi \sigma dx
    &\leq \|\sigma\|_{L^2}\|\rho\|_{L^4}^2\\
    &\leq C\|\sigma\|_{L^2}\|\rho\|_{L^2}^{1/2}\|\nabla\rho\|_{L^2}^{3/2}\\
    &\leq \frac12\|\nabla\rho\|_{L^2}^2
      + C\|\sigma\|_{L^2}^4\|\rho\|_{L^2}^2.
  \end{aligned}
\end{equation}

Thus we get the following estimate
\begin{equation}\label{eq:4.8}
  \frac{d}{dt}(\| \rho \|_{L^2}^2 + \| \sigma \|_{L^2}^2) + \| \nabla\sigma \|_{L^2}^2 + \| \nabla\rho \|_{L^2}^2 \leq C\|\sigma\|_{L^2}^4\|\rho\|_{L^2}^2.
\end{equation}

Let $M(t) = \| \nabla v^{\varepsilon} \|_{L^2}^2 + \| \rho \|_{L^2}^2 + \| \sigma \|_{L^2}^2$, summing \eqref{eq:4.4} and \eqref{eq:4.8} up derives that for $\alpha\geq 1$,
\begin{align*}
  M'(t) +  \| \Lambda^{1+\alpha} v^{\varepsilon} \|_{L^2}^2 + \frac{3}{4}\| \nabla\rho \|_{L^2}^2 + \| \nabla\sigma \|_{L^2}^2\leq  C(1+M(t)^{10}) + C(z^{16}+z^{-16}) + z^4 + C_f + C.
\end{align*}
In sight of the Galerkin method, we can obtain the existence of local solutions (See lemma 9.2 in \cite{Robinson16book}).

Next we prove the uniqueness. Assume $(v_1^{\varepsilon},c_{11},c_{21})$ and $(v_2^{\varepsilon},c_{12},c_{22})$ be two solutions of system \eqref{eq:rp-system}. Let $\rho_1=c_{11}-c_{21},\rho_2=c_{12}-c_{22}, \sigma_1=c_{11}+c_{21},\sigma_2=c_{12}+c_{22}$ and write $v^{\varepsilon}=v^{\varepsilon}_1 - v^{\varepsilon}_2,\rho=\rho_1-\rho_2,\sigma=\sigma_1-\sigma_2$. Then we introduce the following system
\begin{align}\label{eq:uniqueness}
\begin{cases}
    \partial_t v^{\varepsilon} + \Lambda^{2\alpha}v^{\varepsilon} = - z^{-1}(B(v^{\varepsilon}_1,v^{\varepsilon}_1) - B(v^{\varepsilon}_2,v^{\varepsilon}_2)) + z\mathbb{P}(\rho_2 \nabla \Phi_2 - \rho_1 \nabla \Phi_1),\\
    \partial_t \rho + z^{-1}(v^{\varepsilon}_1\cdot \nabla \rho_1 - v^{\varepsilon}_2\cdot \nabla \rho_2) = \Delta \rho + \nabla\cdot (\sigma_1 \nabla \Phi_1 - \sigma_2 \nabla \Phi_2),\\
    \partial_t \sigma + z^{-1}(v^{\varepsilon}_1\cdot \nabla \sigma_1 - v^{\varepsilon}_2\cdot \nabla \sigma_2)  = \Delta \sigma + \nabla\cdot (\rho_1 \nabla \Phi_1 - \rho_2 \nabla \Phi_2).
\end{cases}
\end{align}

Taking the inner product of the first equation in system \eqref{eq:uniqueness} with $v^{\varepsilon}$, we obtain that
\begin{equation}\label{eq:uniqueness-1}
\begin{aligned}
    \frac{1}{2} &\frac{d}{dt} \| v^{\varepsilon}\|_{L^2}^2 + \|\Lambda^{\alpha}v^{\varepsilon}\|_{L^2}^2\\
    &= -z^{-1} \int_{\mathbb{T}^{3}} (v^{\varepsilon}_1\cdot \nabla v^{\varepsilon}_1 - v^{\varepsilon}_2\cdot \nabla v^{\varepsilon}_2) \cdot v^{\varepsilon} dx + z\int_{\mathbb{T}^{3}} (\rho_2 \nabla \Phi_2 - \rho_1 \nabla \Phi_1)\cdot v^{\varepsilon} dx\\
    &= -z^{-1} \int_{\mathbb{T}^{3}} (v^{\varepsilon}\cdot \nabla v^{\varepsilon}_1 + v^{\varepsilon}_2\cdot \nabla v^{\varepsilon}) \cdot v^{\varepsilon} dx - z\int_{\mathbb{T}^{3}} (\rho \nabla \Phi_1 + \rho_2 \nabla \Phi)\cdot v^{\varepsilon} dx\\
    &= F_4 + F_5.
\end{aligned}
\end{equation}
Proceeding as in \eqref{eq:F1}, we have
\begin{equation*}
  \begin{aligned}
    F_4%
    &\leq z^{-1} \|v^\varepsilon\|_{L^4}\| v^\varepsilon\|_{L^2}
         \|\nabla v_1^\varepsilon\|_{L^4}\\
    &\leq Cz^{-1}\| v^\varepsilon \|_{L^2}^{\frac{8\alpha-3}{4\alpha}} \| \Lambda^\alpha v^\varepsilon \|_{L^2}^{\frac{3}{4\alpha}} \| \nabla v^\varepsilon_1 \|_{L^2}^{1/4} \| \Delta v^\varepsilon_1 \|_{L^2}^{3/4}\\
    &\leq \frac{1}{4}\| \Lambda^{\alpha} v^\varepsilon \|_{L^2}^2 + C(1+z^{-2}) \| v^\varepsilon \|_{L^2}^2 \| \nabla v^\varepsilon_1 \|_{L^2}^{\frac{2\alpha}{8\alpha-3}} \| \Delta v^\varepsilon_1 \|_{L^2}^{\frac{6\alpha}{8\alpha-3}}.\\
  \end{aligned}
\end{equation*}
Meanwhile, employing elliptic regularity
\[
\| \nabla \Phi \|_{L^\infty} \leq C \| \rho \|_{L^4},\qquad \|\nabla\Phi\|_{L^6}\leq C\|\rho\|_{L^2}
\] yields
\begin{equation*}
  \begin{aligned}
    F_5%
    &\leq z\bigl(\|\rho\|_{L^2}\|\nabla\Phi_1 \|_{L^\infty}
       +\|\rho_2\|_{L^2}\|\nabla\Phi\|_{L^\infty}\bigr)\| v^\varepsilon\|_{L^2}\\
    &\leq Cz(\| \rho_1 \|_{L^4} \| \rho \|_{L^2} + \| \rho_2 \|_{L^2} \| \rho \|_{L^4})\| v^\varepsilon \|_{L^2} \\
    &\leq Cz( \| \nabla \rho_1 \|_{L^2} \| \rho \|_{L^2} + \| \rho_2 \|_{L^2} \| \rho \|_{L^2}^{1/4} \| \nabla \rho \|_{L^2}^{3/4}) \| v^\varepsilon \|_{L^2}\\
    &\leq \frac{1}{8}\| \nabla \rho \|_{L^2}^2 + C(1 + z^2\| \nabla \rho_1 \|_{L^2}^2 + z^2\| \rho_2 \|_{L^2}^2)(\| v^\varepsilon \|_{L^2}^2 + \| \rho \|_{L^2}^2).
  \end{aligned}
\end{equation*}

Next, taking the inner product of the second equation in system \eqref{eq:uniqueness} with $\rho$, we obtain that
\begin{equation}\label{eq:uniqueness-2}
  \begin{aligned}
    \frac{1}{2} &\frac{d}{dt} \| \rho \|_{L^2}^2 + \| \nabla\rho \|_{L^2}^2\\
    &= -z^{-1} \int_{\mathbb{T}^{3}} (v^{\varepsilon}_1\cdot \nabla \rho_1 - v^{\varepsilon}_2\cdot \nabla \rho_2) \rho dx + \int_{\mathbb{T}^{3}} \nabla\cdot(\sigma_1 \nabla \Phi_1 - \sigma_2 \nabla \Phi_2)\rho dx\\
    &= -z^{-1} \int_{\mathbb{T}^{3}} (v^{\varepsilon}\cdot \nabla \rho_1 + v^{\varepsilon}_2\cdot \nabla \rho) \rho dx + \int_{\mathbb{T}^{3}} \nabla\cdot(\sigma \nabla \Phi_1 + \sigma_2 \nabla \Phi)\rho dx\\
    &= F_6 + F_7.
  \end{aligned}
\end{equation}

By a similar method as in \eqref{eq:F2}, since $\alpha \geq 2$, it is easy to obtain
\begin{equation*}
  \begin{aligned}
    F_6%
    &\leq z^{-1}\| v^{\varepsilon} \|_{L^\infty} \| \nabla \rho_1^{\varepsilon} \|_{L^2}  \| \rho \|_{L^2}\\
    &\leq Cz^{-1} \| \Delta v^{\varepsilon}\|_{L^2} \| \nabla\rho_1^{\varepsilon} \|_{L^2}  \| \rho \|_{L^2}\\
    &\leq \frac{1}{8}\|\Lambda^{\alpha}v^{\varepsilon}\|_{L^2}^2  + Cz^{-2}\| \nabla\rho_1^{\varepsilon} \|_{L^2}^2  \| \rho \|_{L^2}^2\\
  \end{aligned}
\end{equation*}
and
\begin{equation*}
  \begin{aligned}
    F_7%
    &\leq (\| \sigma \|_{L^2}\| \nabla \Phi_1^{\varepsilon} \|_{L^\infty}  \| \nabla \rho \|_{L^2} + \| \sigma_2^{\varepsilon} \|_{L^2} \| \nabla \Phi \|_{L^\infty} \| \nabla \rho \|_{L^2})\\
    &\leq C (\| \sigma \|_{L^2} \| \rho_1^{\varepsilon} \|_{L^4} \| \nabla\rho \|_{L^2} + \| \sigma_2^{\varepsilon} \|_{L^2} \| \rho \|_{L^4} \| \nabla\rho \|_{L^2})\\
    &\leq C (\| \sigma \|_{L^2} \| \nabla\rho_1^{\varepsilon} \|_{L^2} \| \nabla\rho \|_{L^2} + \| \sigma_2^{\varepsilon} \|_{L^2} \| \rho\|_{L^2}^{\frac{1}{4}} \| \nabla\rho \|_{L^2}^{\frac{7}{4}})\\
    &\leq \frac{1}{4}\| \nabla\rho \|_{L^2}^2 + C(\| \nabla\rho_1^{\varepsilon} \|_{L^2}^2 + \| \sigma_2^{\varepsilon} \|_{L^2}^8) (\| \sigma \|_{L^2}^2 + \| \rho \|_{L^2}^2).
  \end{aligned}
\end{equation*}

In the end, taking the inner product of the third equation in system \eqref{eq:uniqueness} with $\sigma$, we obtain
\begin{equation}\label{eq:uniqueness-3}
  \begin{aligned}
    \frac{1}{2} &\frac{d}{dt} \| \sigma \|_{L^2}^2 + \| \nabla\sigma \|_{L^2}^2\\
    &= -z^{-1} \int_{\mathbb{T}^{3}} (v^{\varepsilon}_1\cdot \nabla \sigma_1 - v^{\varepsilon}_2\cdot \nabla \sigma_2) \sigma dx + \int_{\mathbb{T}^{3}} \nabla\cdot(\rho_1 \nabla \Phi_1 - \rho_2 \nabla \Phi_2)\sigma dx\\
    &= -z^{-1} \int_{\mathbb{T}^{3}} (v^{\varepsilon}\cdot \nabla \sigma_1 + v^{\varepsilon}_2\cdot \nabla \sigma) \sigma dx + \int_{\mathbb{T}^{3}} \nabla\cdot(\rho \nabla \Phi_1 + \rho_2 \nabla \Phi)\sigma dx\\
    &= F_8 + F_9.
  \end{aligned}
\end{equation}
Since $\alpha \geq 2$, we have
\begin{equation*}
  \begin{aligned}
    F_8%
    &\leq z^{-1}\| v^{\varepsilon} \|_{L^\infty} \| \nabla \sigma_1^{\varepsilon} \|_{L^2}  \| \sigma \|_{L^2}\\
    &\leq Cz^{-1} \| \Delta v^{\varepsilon}\|_{L^2} \| \nabla\sigma_1^{\varepsilon} \|_{L^2}  \| \sigma \|_{L^2}\\
    &\leq \frac18\|\Lambda^{\alpha}v^{\varepsilon}\|_{L^2}^2 + Cz^{-2}\| \nabla\sigma_1^{\varepsilon} \|_{L^2}^2  \| \sigma \|_{L^2}^2\\
  \end{aligned}
\end{equation*}
and
\begin{equation*}
  \begin{aligned}
    F_9%
    &\leq (\| \rho \|_{L^2}\| \nabla \Phi_1^{\varepsilon} \|_{L^\infty}  \| \nabla \sigma \|_{L^2} + \| \rho_2^{\varepsilon} \|_{L^2} \| \nabla \Phi \|_{L^\infty} \| \nabla \sigma \|_{L^2})\\
    &\leq C (\| \rho \|_{L^2} \| \rho_1^{\varepsilon} \|_{L^4} \| \nabla\sigma \|_{L^2} + \| \rho_2^{\varepsilon} \|_{L^2} \| \rho \|_{L^4} \| \nabla\sigma \|_{L^2})\\
    &\leq C (\| \rho \|_{L^2} \| \nabla\rho_1^{\varepsilon} \|_{L^2} \| \nabla\sigma \|_{L^2} + \| \rho_2^{\varepsilon} \|_{L^2} \| \rho \|_{L^2}^{\frac{1}{4}} \| \nabla\rho \|_{L^2}^{\frac{3}{4}} \| \nabla\sigma \|_{L^2})\\
    &\leq \frac14\| \nabla\sigma \|_{L^2}^2 + \frac14\| \nabla\rho \|_{L^2}^2 + C(\| \nabla\rho_1^{\varepsilon} \|_{L^2}^2 + \| \rho_2^{\varepsilon} \|_{L^2}^8)\| \rho \|_{L^2}^2.
  \end{aligned}
\end{equation*}

Summing \eqref{eq:uniqueness-1}-\eqref{eq:uniqueness-3} up, we can obtain
\begin{equation}\label{eq:4.12}
    \frac{d}{dt}(\| v^{\varepsilon}\|_{L^2}^2 + \| \rho \|_{L^2}^2 + \| \sigma \|_{L^2}^2 ) \leq C(t) (\| v^{\varepsilon}\|_{L^2}^2 + \| \rho \|_{L^2}^2 + \| \sigma \|_{L^2}^2)
\end{equation}
where
\[
\begin{aligned}
    C(t)=C\biggl[(1+z^{-2})\| \nabla v^\varepsilon_1 \|_{L^2}^{\frac{2\alpha}{8\alpha-3}} \| \Delta v^\varepsilon_1 \|_{L^2}^{\frac{6\alpha}{8\alpha-3}}
       +(1+z^2+z^{-2})\sum_{j=1}^2\|\nabla\rho_j^\varepsilon\|_{L^2}^2\\
       {}+z^{-2}\|\nabla\sigma_1^\varepsilon\|_{L^2}^2
       +\|\sigma_2^\varepsilon\|_{L^2}^8+\|\rho_2^\varepsilon\|_{L^2}^8\biggr].
\end{aligned}
\]
In the proof of existence, we have obtained that for all $t\in [0,T_0]$,
\[
\int_{0}^{t} C(s) ds < \infty,
\] and the uniqueness is then established.
\end{proof}

The following theorem establishes the continuity of solutions with respect to initial data.
\begin{theorem}\label{thm3}
    Let $(v_{0}^{\varepsilon},c_1(0),c_2(0))\in H^1\times L^2\times L^2$. Then, the solution of \eqref{eq:real-system} is continuous in initial data.
\end{theorem}
\begin{proof}
    The result follows immediately from the Gronwall lemma applied to \eqref{eq:4.12}.
\end{proof}

Next, we prove the existence of regular solutions, subject to an additional condition \eqref{assumption}.

\begin{theorem}\label{thm:4.2}
  Let $(v_{0}^{\varepsilon},c_1(0),c_2(0))\in H^1\times H^1\times H^1$ and $T>0, \alpha\geq \frac{5}{4}$. Assume that $(v^{\varepsilon},c_1,c_2)$ is the solution of system \eqref{eq:real-system} on $[0,T]$ satisfying
  \begin{equation}\label{assumption}
    \int_{0}^{T} (1+\| \sigma \|_{L^2}^8) dt\leq C\int_{0}^{T} (1+\| c_1 \|_{L^2}^8 + \| c_2 \|_{L^2}^8) dt < \infty.
  \end{equation}
  Then $v^{\varepsilon}\in L^{\infty}(0,T;H^{1}) \cap L^{2}(0,T;H^{1+\alpha})$ and $c_1,c_2\in L^{\infty}(0,T;H^{1})\cap L^{2}(0,T;H^{2})$.
\end{theorem}
\begin{proof}
The differential inequality \eqref{eq:4.8} implies
\[
\begin{aligned}
    \frac{d}{dt}&(\| \rho \|_{L^2}^2 + \| \sigma \|_{L^2}^2) + \| \nabla\sigma \|_{L^2}^2 + \| \nabla\rho \|_{L^2}^2\\
    &\leq C\|\sigma\|_{L^2}^4\|\rho\|_{L^2}^2\\
    &\leq C(\|\sigma\|_{L^2}^2+\|\rho\|_{L^2}^2)
           (1+\|c_1^\varepsilon\|_{L^2}^8+\|c_2^\varepsilon\|_{L^2}^8).
\end{aligned}
\]%
Combining with the assumption \eqref{assumption} we can obtain
\[
c_1,c_2\in L^{\infty}(0,T;L^2)\cap L^2(0,T;H^1).
\]

Next, we reconsider \eqref{eq:3.1} with $\frac{5}{4}\leq \alpha < \frac{5}{2}$, using Gagliardo-Nirenberg and Young inequalities, we have
\begin{equation}\label{eq:3.14}
  \begin{aligned}
    F_1%
    &\leq z^{-1}\| \nabla v^{\varepsilon} \|_{L^{3}}^{3}\\
    &\leq Cz^{-1}\| \nabla v^{\varepsilon} \|_{L^2}^{\frac{6\alpha-5}{2\alpha}} \| \Lambda^{\frac{3\alpha+5}{5}}v^{\varepsilon} \|_{L^2}^{\frac{5}{2\alpha}}\\
    &\leq Cz^{-1}\| \nabla v^{\varepsilon} \|_{L^2}^{\frac{6\alpha-5}{2\alpha}} \| \Lambda^{1+\alpha}v^{\varepsilon} \|_{L^2}^{\frac{5-2\alpha}{2\alpha}} \| \Lambda^{\alpha}v^{\varepsilon} \|_{L^2}\\
    &\leq \frac{1}{4}\| \Lambda^{1+\alpha}v^{\varepsilon} \|_{L^2}^2 + Cz^{\frac{4\alpha}{5-6\alpha}}\| \Lambda^{\alpha}v^{\varepsilon} \|_{L^2}^{\frac{4\alpha}{6\alpha-5}} \| \nabla v^{\varepsilon} \|_{L^2}^2\\
    &\leq \frac{1}{4}\| \Lambda^{1+\alpha}v^{\varepsilon} \|_{L^2}^2 + C(1 + z^{-2}\| \Lambda^{\alpha}v^{\varepsilon} \|_{L^2}^2) \| \nabla v^{\varepsilon} \|_{L^2}^2,
  \end{aligned}
\end{equation} and for $\alpha\geq \frac{5}{2}$ we have the similar result.

Next, taking the inner product of the first equation in system \eqref{eq:rp-system} with $v^{\varepsilon}$, we have
\begin{equation}
  \begin{aligned}
    \frac{1}{2}\frac{d}{dt}\| v^{\varepsilon} \|_{L^2}^2 + \| \Lambda^{\alpha}v^{\varepsilon} \|_{L^2}^2%
    &= -z\int_{\mathbb{T}^{3}} \rho\nabla\Phi\cdot v^{\varepsilon} dx
          +z\int_{\mathbb{T}^{3}} f\cdot v^{\varepsilon} dx\\
    &\leq z\|\rho\|_{L^2}\|\nabla\Phi\|_{L^6}\|v^{\varepsilon}\|_{L^3}
          +z\|f\|_{L^2}\|v^{\varepsilon}\|_{L^2}\\
    &\leq \frac12\|\Lambda^\alpha v^{\varepsilon}\|_{L^2}^2
          +Cz^2\bigl(\|\rho\|_{L^2}^4+\|f\|_{L^2}^2\bigr).
  \end{aligned}
\end{equation}

Thus, we can obtain
\[
\| v^{\varepsilon} \|_{L^2}^2 + \int_{0}^{t} \| \Lambda^{\alpha}v^{\varepsilon} \|_{L^2}^2 ds \leq C_T,\quad t\in [0,T],
\]
which and \eqref{eq:3.1},\eqref{eq:3.14} imply that for $\alpha  \geq \frac{5}{4}$ 
\[
\| \nabla v^{\varepsilon} \|_{L^2}^2 + \int_{0}^{t} \| \Lambda^{1+\alpha}v^{\varepsilon} \|_{L^2}^2 ds \leq C_T, \quad t\in [0,T].
\]

Therefore, we prove that for $\alpha\geq \frac{5}{4}$
\[
v^{\varepsilon}\in L^{\infty}(0,T;H^{1}) \cap L^{2}(0,T;H^{1+\alpha}).
\]

Next, multiplying $-\Delta\rho$ to the equation for $\rho$ in \eqref{eq:rp-system}, integrating over $\mathbb{T}^{3}$ yields
\begin{equation}\label{eq:4.16}
  \begin{aligned}
    \frac{1}{2}\frac{d}{dt}\| \nabla\rho \|_{L^2}^2 + \| \Delta\rho \|_{L^2}^2%
    &= z^{-1}\int_{\mathbb{T}^{3}} (v^{\varepsilon}\cdot\nabla)\rho \Delta \rho dx - \int_{\mathbb{T}^{3}} \nabla\cdot(\sigma \nabla \Phi)\Delta \rho dx\\
    &:= F_{10} + F_{11}.
  \end{aligned}
\end{equation}

By H\"older, Sobolev embedding and Young inequalities we have
\begin{equation}
  \begin{aligned}
    F_{10}%
    &\leq z^{-1}\| v^{\varepsilon} \|_{L^6} \| \nabla\rho \|_{L^3} \| \Delta\rho \|_{L^2}\\
    &\leq Cz^{-1}\| \nabla v^{\varepsilon} \|_{L^2} \| \nabla\rho \|_{L^2}^{\frac{1}{2}} \| \Delta\rho \|_{L^2}^{\frac{3}{2}}\\
    &\leq \frac{1}{8}\| \Delta\rho \|_{L^2}^2 + C z^{-4}\| \nabla v^{\varepsilon} \|_{L^2}^4 \| \nabla\rho \|_{L^2}^2
  \end{aligned}
\end{equation}
and
\begin{equation}
  \begin{aligned}
    F_{11}%
    &= -\int_{\mathbb{T}^{3}} \sigma\Delta\Phi\Delta\rho dx
       -\int_{\mathbb{T}^{3}} (\nabla\sigma\cdot\nabla\Phi)\Delta\rho dx\\
    &\leq C\|\Delta\rho\|_{L^2}\|\nabla\rho\|_{L^2}
          \bigl(\|\nabla\sigma\|_{L^2}+|\overline{\sigma}|\bigr)\\
    &\leq \frac38\|\Delta\rho\|_{L^2}^2
          +C\bigl(\|\nabla\sigma\|_{L^2}^2+|\overline{\sigma}|^2\bigr)
              \|\nabla\rho\|_{L^2}^2.
  \end{aligned}
\end{equation}

Thus we can obtain
\[
\frac{d}{dt}\| \nabla\rho \|_{L^2}^2 + \| \Delta\rho \|_{L^2}^2 \leq C(z^{-4}\| \nabla v^{\varepsilon} \|_{L^2}^4 + \|\nabla\sigma\|_{L^2}^2+|\overline{\sigma}|^2) \| \nabla\rho \|_{L^2}^2,
\]
which imply that
\begin{equation}\label{thm:3.2-1}
\| \nabla\rho \|_{L^2}^2 + \int_{0}^{t} \| \Delta\rho \|_{L^2}^2 ds \leq C_T,\quad t\in[0,T].
\end{equation}

Multiplying $-\Delta\sigma$ to the equation for $\sigma$ in \eqref{eq:rp-system}, integrating over $\mathbb{T}^{3}$ we derive
\begin{equation}\label{eq:4.20}
  \begin{aligned}
    \frac{1}{2}\frac{d}{dt}\| \nabla\sigma \|_{L^2}^2 + \| \Delta\sigma \|_{L^2}^2%
    &= z^{-1}\int_{\mathbb{T}^{3}} (v^{\varepsilon}\cdot\nabla)\sigma \Delta \sigma dx - \int_{\mathbb{T}^{3}} \nabla\cdot(\rho \nabla \Phi)\Delta \sigma dx\\
    &= F_{12} + F_{13}.
  \end{aligned}
\end{equation}

By H\"older, Sobolev embedding and Young inequalities, we have
\begin{equation}
  \begin{aligned}
    F_{12}%
    &\leq z^{-1}\| v^{\varepsilon} \|_{L^6} \| \nabla\sigma \|_{L^3} \| \Delta\sigma \|_{L^2}\\
    &\leq Cz^{-1}\| \nabla v^{\varepsilon} \|_{L^2} \| \nabla\sigma \|_{L^2}^{\frac{1}{2}} \| \Delta\sigma \|_{L^2}^{\frac{3}{2}}\\
    &\leq \frac{1}{8}\| \Delta\sigma \|_{L^2}^2 + Cz^{-4} \| \nabla v^{\varepsilon} \|_{L^2}^4 \| \nabla\sigma \|_{L^2}^2
  \end{aligned}
\end{equation}
and
\begin{equation}
  \begin{aligned}
    F_{13}%
    &= -\int_{\mathbb{T}^{3}} \rho \Delta \Phi \Delta \sigma dx - \int_{\mathbb{T}^{3}} (\nabla\rho\cdot \nabla\Phi) \Delta\sigma dx\\
    &\leq (\| \rho \|_{L^3}\| \Delta \Phi \|_{L^6}\| \Delta\sigma \|_{L^2}  + \| \nabla\rho \|_{L^2}  \| \nabla\Phi \|_{L^\infty}\| \Delta \sigma \|_{L^2})\\
    &\leq C(\| \nabla\rho \|_{L^2} \| \rho \|_{L^6}\| \Delta\sigma \|_{L^2} + \| \nabla\rho \|_{L^2} \| \rho \|_{L^4}\| \Delta\sigma \|_{L^2})\\
    &\leq C\| \nabla\rho \|_{L^2}^2 \| \Delta\sigma \|_{L^2}\\
    &\leq \frac{3}{8}\| \Delta\sigma \|_{L^2}^2 + C\| \nabla\rho \|_{L^2}^4.
  \end{aligned}
\end{equation}

Thus, we get
\[
\frac{d}{dt}\| \nabla\sigma \|_{L^2}^2 + \| \Delta\sigma \|_{L^2}^2 \leq Cz^{-4}\| \nabla v^{\varepsilon}\|_{L^2}^4 \| \nabla\sigma \|_{L^2}^2 + C\| \nabla\rho \|_{L^2}^4,
\]
which imply that
\begin{equation}\label{thm:3.2-2}
  \| \nabla\sigma \|_{L^2}^2 + \int_{0}^{t} \| \Delta\sigma \|_{L^2}^2 ds \leq C_T,\quad t\in[0,T].
\end{equation}

Note that \eqref{thm:3.2-1} and \eqref{thm:3.2-2} imply
\[
c_1,c_2\in L^{\infty}(0,T;H^1)\cap L^2(0,T;H^2).
\]
\end{proof}
\begin{remark}\label{rmk:4.4}
    Under the conditions of Theorem \ref{thm:4.2}, $c_1(t),c_2(t)\geq 0$ when $c_1(0),c_2(0)\geq 0$ for $0\leq t\leq T$, see \cite{Constantin2019arma}.
\end{remark}

\begin{lemma}\label{lem:4.4}
Let $(v_0^{\varepsilon},c_1(0),c_2(0))\in H\times L^2\times L^2$ and suppose that $c_i^{\varepsilon}(t)\geq 0$ for $t\geq 0$.  Then there exist inequalities satisfying
 \begin{equation}\label{eq:4.24}
     \|\sigma-\overline{\sigma}\|_{L^2}^2 + \| \rho \|_{L^2}^2\leq e^{-2Ct}(\| \rho_0 \|_{L^2}^2 + \|\sigma_0-\overline{\sigma}\|_{L^2}^2)
 \end{equation}
    and
 \begin{equation}\label{eq:4.25}
     \int_{t}^{t+T}(\| \nabla\sigma \|_{L^2}^2 + \| \nabla\rho \|_{L^2}^2 + \| \rho \|_{L^3}^3)ds \leq \frac{1}{2}(\|\sigma_0-\overline{\sigma}\|_{L^2}^2 + \| \rho_0 \|_{L^2}^2) e^{-2Ct}
 \end{equation} for $t\geq 0, T> 0$.
\end{lemma}

\begin{proof}
We recall that $\sigma$ and $\rho$ obey
\begin{align}\label{lem:4.1-1}
  \begin{cases}
    \partial_t \sigma + z^{-1}(v^{\varepsilon}\cdot \nabla) \sigma = \Delta \sigma + \nabla\cdot (\rho \nabla \Phi),\\
    \partial_t \rho + z^{-1}(v^{\varepsilon}\cdot \nabla) \rho = \Delta \rho + \nabla\cdot (\sigma \nabla \Phi).
  \end{cases}
\end{align}

Then, taking inner product of the equations of system \eqref{lem:4.1-1} with $\sigma,\rho$ over $\mathbb{T}^3$ respectively, summing them up to get
\[
\frac{d}{dt}(\|\sigma-\overline{\sigma}\|_{L^2}^2 + \| \rho \|_{L^2}^2) + 2(\| \nabla\rho \|_{L^2}^2 + \| \nabla\sigma \|_{L^2}^2) = 2\int_{\mathbb{T}^{3}} \rho \Delta \Phi \sigma dx = -2\int_{\mathbb{T}^{3}} (\rho)^2 \sigma dx.
\]
Since $|\rho| \leq \sigma$, we have
\begin{align}\label{eq:4.27}
   \frac{d}{dt}(\|\sigma-\overline{\sigma}\|_{L^2}^2 + \| \rho \|_{L^2}^2) + 2(\| \nabla\rho \|_{L^2}^2 + \| \nabla\sigma \|_{L^2}^2) + 2 \| \rho \|_{L^3}^3 \leq 0.
\end{align}

By Poincar\'e and Gronwall inequalities, we get
\[
\|\sigma-\overline{\sigma}\|_{L^2}^2 + \| \rho \|_{L^2}^2\leq e^{-2Ct}(\| \rho_0 \|_{L^2}^2 + \|\sigma_0-\overline{\sigma}\|_{L^2}^2),\quad t\geq 0.
\]
Then \[
\int_{t}^{t+T} (\| \nabla\sigma \|_{L^2}^2 + \| \nabla\rho \|_{L^2}^2 + \| \rho \|_{L^3}^3 ) ds \leq \frac{1}{2} (\| \rho_0 \|_{L^2}^2 + \|\sigma_0-\overline{\sigma}\|_{L^2}^2 )e^{-2Ct}.
\]
\end{proof}

Finally, equipped with the results established above, we are now in a position to show that the local solution can be extended to a strong solution on $[0,T]$ for $T>0$.

\begin{theorem}\label{thm:4.5}
  Let $(v^{\varepsilon}_0,c_1(0),c_2(0))\in (H^1\cap H)\times H^1\times H^1$ and $c_1(0),c_2(0)\geq 0$. For $\alpha\geq \frac{5}{4}, T > 0$, there exists a unique solution $(v^{\varepsilon},c_1,c_2)$ satisfying $c_1(t),c_2(t) \geq 0$ on $[0,T]$ and
  \[
    v^{\varepsilon}\in L^{\infty}(0,T;H^1)\cap L^2(0,T;H^{1+\alpha}), c_1,c_2\in L^{\infty}(0,T;H^1)\cap L^2(0,T;H^2).
  \]
\end{theorem}
\begin{proof}
    By the local existence theorem (Theorem \ref{thm:4.1}), there exists a positive time $T_0$, depending only on the $H^1$-norm of the initial data, such that a solution exists in $H^1$ on $[0,T_0]$. Remark \ref{rmk:4.4} ensures that $c_1(t),c_2(t)\geq 0$. Moreover, the inequality \eqref{eq:4.24} holds on $[0,T_0]$. By the theorem \ref{thm:4.2} the solution is bounded in $H^1$.  Applying the local existence theorem again with initial time $T_0$, we extend the solution to $T_1>T_0$, and the inequality remains valid on $[0,T_1]$. Since the inequality holds as long as $c_1(t),c_2(t)\geq 0$, a standard contradiction argument shows that the solution can be extended to the entire interval $[0,T]$.

    The uniqueness of strong solutions for $\alpha\geq\frac54$
    follows from the same arguments as in the proof of
    Theorem~\ref{thm:4.1}, with modifications to the
    estimates of $F_6$ and $F_8$ by using the higher-order
    regularity of $\rho$ and $\sigma$ established in \ref{thm:4.2}.
\end{proof}

\section{Uniform Estimates of Solutions}

In the previous section, we have proved existence, uniqueness, and continuous dependence of solutions with respect to initial data. Let us denote the solution of system \eqref{eq:rp-system} by
\begin{align*}
 x^\varepsilon(t) = (v^\varepsilon(t,w,t_0,v^\varepsilon_0),\sigma(t,w,t_0,\sigma_0),\rho(t,w,t_0,\rho_0)).
\end{align*}

By Theorem \ref{thm3}, $x^\varepsilon(t)$ is continuous with respect to initial data and measurable in $w \in \Omega$. Thus it is clear that the mapping $(v^\varepsilon_0,\sigma_0,\rho_0)\mapsto(v^\varepsilon(t,\omega,t_0,v^\varepsilon_0),\sigma(t,\omega,t_0,\sigma_0),\rho(t,\omega,t_0,\rho_0))$ is continuous for all $t \geq t_0$. These guarantee that we can define a cocycle $S(t,\omega)$ by
	\begin{align*}
		S(t,\omega)x_0&= (u,\sigma,\rho)\\
        &=(z^{-1}(t,\omega)v^\varepsilon(t,\omega,0,u_0),\sigma(t,\omega,0,\sigma_0),\rho(t,\omega,0,\rho_0)),~t \geq 0,
	\end{align*}
	where $x_0= ( u_0,\sigma_0,\rho_0 )$.
	By Definition \ref{def:3.1}, it is easy to find that $S(t,\omega)$ is a continuous RDS on $H$ over ${\{\theta_t\}}_{t \in \mathbb{R}}$ and $(\Omega,\mathcal{F},P,{\{\theta_t\}}_{t \in \mathbb{R}})$, which implies that
	\begin{align*}
		S(t,\theta_{-t}\omega) x_0=S(0,\omega,-t,x_0).
	\end{align*}

The following estimates are obtained for pullback solutions with bounded initial data and fixed ionic masses. The random constants introduced below are independent of the individual initial datum once the pullback time is sufficiently large. For consistency, we impose the following hypothesis:
\begin{Hypothesis}\label{hyp:5.1}
    Let $x(t_0)\in (H^1\cap H)\times H^1\times H^1$ and suppose that $c_1,c_2(t_0)\geq 0$.
\end{Hypothesis}
\begin{remark}\label{rmk:5.2}
   Suppose hypothesis \ref{hyp:5.1} holds, then $c_1(t),c_2(t)\geq 0$ for $t_0\leq t\leq T$, see \cite{Constantin2019arma}.
\end{remark}

\begin{lemma}\label{lem:5.3}
    Suppose hypothesis \ref{hyp:5.1} holds, Then
    \begin{align}\label{eq:5.1}
        \|\sigma(t)-\overline{\sigma}\|_{L^2}^{2} + \|\rho(t)\|_{L^2}^{2} &\leq (\|\sigma(t_0)-\overline{\sigma}\|_{L^2}^{2} + \|\rho(t_0)\|_{L^2}^{2})e^{2(t_0-t)},
    \end{align}
    \begin{equation}\label{eq:5.3}
    \begin{aligned}
        \|v^\varepsilon(t)\|_{L^2}^{2} \leq {e}^{-t} \left(\|v^\varepsilon(t_0)\|_{L^2}^{2} {e}^{t_0} + C\int_{t_{0}}^{t} z^2(\|\rho(s) \|_{L^2}^{4} + \|f\|_{L^2}^2) {e}^s ds \right).
    \end{aligned}
    \end{equation}
\end{lemma}
\begin{proof}
Thanks to Lemma \ref{lem:4.4}, we obtain \eqref{eq:5.1}. Next, we prove \eqref{eq:5.3}.

Taking the inner product of the first equation in \eqref{eq:rp-system} with $v^\varepsilon$ yields
     \begin{equation}\label{eq:5.4}
        \begin{aligned}
        \frac12\frac{d}{dt}\|v^\varepsilon\|_{L^2}^2
        +\|\Lambda^\alpha v^\varepsilon\|_{L^2}^2
        &\leq z\|\rho\|_{L^2}
        \|\nabla\Phi\|_{L^6}\|v^\varepsilon\|_{L^3}
        +z\|f\|_{L^2}\|v^\varepsilon\|_{L^2}\\
        &\leq Cz\left(\|\rho\|_{L^2}^2+\|f\|_{L^2}\right)
        \|\Lambda^\alpha v^\varepsilon\|_{L^2}\\
        &\leq \frac12\|\Lambda^\alpha v^\varepsilon\|_{L^2}^2
        +Cz^2\left(\|\rho\|_{L^2}^4+\|f\|_{L^2}^2\right).
        \end{aligned}
\end{equation}
By Poincar\'e and the Gronwall inequalities, we get \eqref{eq:5.3}.
\end{proof}

\begin{lemma}\label{lem:5.4}
Suppose Hypothesis \ref{hyp:5.1} holds. For every $E>0$,
there exists $t(\omega,E)\leq -3$ such that, whenever
$|x(t_0)|<E$ and $t_0\leq t(\omega,E)$, we have
\begin{align}
    &\|\rho(t,\omega,t_0,\rho_0)\|_{L^2}^2
    \leq I_1,\label{eq:5.5}\\
    &\|\sigma(t,\omega,t_0,\sigma_0)\|_{L^2}^2
    \leq I_1,\label{eq:5.6}\\
    &\|v^\varepsilon(t,\omega,t_0,z(t_0,\omega)u_0)\|_{L^2}^2
    \leq I_2(\omega),
\end{align}
for all $t\in[-3,0]$, where $I_1$ is a deterministic
constant depending on the prescribed masses, and
$I_2(\omega)$ is a random variable depending on the
forcing, the prescribed masses and the noise path.
\end{lemma}

\begin{proof}
The proof follows the arguments of Lemma 5.4 in
\cite{Yue26sd}. For subsequent higher-order estimates,
we consider the time interval $[-3,0]$ instead of $[-1,0]$.

By Lemma \ref{lem:5.3}, for all $t\in[-3,0]$, we have
\begin{align*}
    \|\sigma(t)-\overline{\sigma}\|_{L^2}^2
    +\|\rho(t)\|_{L^2}^2 \leq 2E^2e^{2(t_0+3)}.
\end{align*}
Choosing the pullback initial time to be sufficiently negative,
we obtain
\[
    \|\rho(t)\|_{L^2}^2\leq I_1,\qquad
    \|\sigma(t)\|_{L^2}^2\leq I_1,
\]
where $I_1=1+|\mathbb{T}^3||\overline{\sigma}|^2$.

Applying the same arguments as in the proof of
Lemma 5.4 of \cite{Yue26sd} to \eqref{eq:5.3},
and noting that $e^{-t}\leq e^3$ for all $t\in[-3,0]$,
we obtain
\[
    \|v^\varepsilon(t)\|_{L^2}^2\leq I_2(\omega),
    \qquad \forall\,t\in[-3,0],
\]
where
\[
I_2(\omega)=Ce^3\left[
    1+\|f\|_{L^2}^2
    \int_{-\infty}^{0}z^2(s,\omega)e^sds
\right].
\]
Since $\omega(t)/t\to0$ as $t\to-\infty$,
$I_2(\omega)$ is finite and independent of the
initial data. This completes the proof.
\end{proof}

\begin{lemma}\label{lem:5.5}
Suppose Hypothesis \ref{hyp:5.1} holds. For every $E>0$,
there exists $t(\omega,E)\leq -3$ such that, whenever
$|x(t_0)|<E$ and $t_0\leq t(\omega,E)$, we have
\begin{align}
    &\int_{-3}^0
    \|\nabla\rho(s,\omega,t_0,\rho_0)\|_{L^2}^2ds
    \leq J_1,\\
    &\int_{-3}^0
    \|\nabla\sigma(s,\omega,t_0,\sigma_0)\|_{L^2}^2ds
    \leq J_1,\\
    &\int_{-3}^0
    \|\Lambda^\alpha v^\varepsilon
    (s,\omega,t_0,z(t_0,\omega)u_0)\|_{L^2}^2ds
    \leq J_2(\omega),
\end{align}
where $J_1$ is a positive deterministic constant,
and $J_2(\omega)$ is a random variable.
\end{lemma}

\begin{proof}
The differential inequality \eqref{eq:4.27} gives
\begin{align}\label{eq:5.7}
    \frac{d}{dt}
    \left(\|\sigma\|_{L^2}^2+\|\rho\|_{L^2}^2\right)
    +2\left(\|\nabla\rho\|_{L^2}^2
    +\|\nabla\sigma\|_{L^2}^2\right)
    \leq 0.
\end{align}
Integrating \eqref{eq:5.7} over $[-3,0]$ yields
\begin{align*}
    &\|\sigma(0)\|_{L^2}^2-\|\sigma(-3)\|_{L^2}^2
    +\|\rho(0)\|_{L^2}^2-\|\rho(-3)\|_{L^2}^2\\
    &\quad+2\int_{-3}^{0}
    \left(\|\nabla\sigma(s)\|_{L^2}^2
    +\|\nabla\rho(s)\|_{L^2}^2\right)ds
    \leq 0.
\end{align*}
It follows from Lemma \ref{lem:5.4} that
\begin{align*}
    &\int_{-3}^{0}
    \left(\|\nabla\sigma(s)\|_{L^2}^2
    +\|\nabla\rho(s)\|_{L^2}^2\right)ds\\
    &\qquad\leq
    \frac12\left(\|\sigma(-3)\|_{L^2}^2
    +\|\rho(-3)\|_{L^2}^2\right)
    \leq I_1=:J_1.
\end{align*}

Integrating \eqref{eq:5.4} over $[-3,0]$, we obtain
\begin{align*}
    &\|v^\varepsilon(0)\|_{L^2}^2
    -\|v^\varepsilon(-3)\|_{L^2}^2
    +\int_{-3}^{0}
    \|\Lambda^\alpha v^\varepsilon(s)\|_{L^2}^2ds\\
    &\quad\leq C\int_{-3}^{0}z^2(s,\omega)
    \left(\|\rho(s)\|_{L^2}^3
    \|\nabla\rho(s)\|_{L^2}
    +\|f\|_{L^2}^2\right)ds.
\end{align*}

Let
\[
    Z_p^*(\omega)=\sup_{s\in[-3,0]}z^p(s,\omega).
\]
By Young's inequality and the preceding estimates,
we have
\begin{align*}
    &\int_{-3}^{0}
    \|\Lambda^\alpha v^\varepsilon(s)\|_{L^2}^2ds\\
    &\quad\leq I_2(\omega)
    +CZ_2^*(\omega)\int_{-3}^{0}
    \left(\|\rho(s)\|_{L^2}^6
    +\|\nabla\rho(s)\|_{L^2}^2
    +\|f\|_{L^2}^2\right)ds\\
    &\quad\leq C\left[
    I_2(\omega)+Z_2^*(\omega)
    \left(3I_1^3+J_1+3\|f\|_{L^2}^2\right)
    \right]\\
    &\quad=:J_2(\omega).
\end{align*}
This completes the proof.
\end{proof}

\begin{lemma}\label{lem:5.6}
Suppose Hypothesis \ref{hyp:5.1} holds. For every $E>0$,
there exists $t(\omega,E)\leq -3$ such that, whenever
$|x(t_0)|<E$ and $t_0\leq t(\omega,E)$, we have
\begin{align}
    &\|\nabla\rho(t,\omega,t_0,\rho_0)\|_{L^2}^2
    \leq I_4(\omega),\quad \forall\,t\in[-1,0],\\
    &\|\nabla\sigma(t,\omega,t_0,\sigma_0)\|_{L^2}^2
    \leq I_4(\omega),\quad \forall\,t\in[-1,0],\\
    &\|\nabla v^\varepsilon
    (t,\omega,t_0,z(t_0,\omega)u_0)\|_{L^2}^2
    \leq I_3(\omega),\quad \forall\,t\in[-2,0].
\end{align}
where $I_3(\omega)$ and $I_4(\omega)$ are positive
random bounds depending on the forcing, the prescribed
masses, and the noise path.
\end{lemma}

\begin{proof}
Taking the inner product of the first equation of the system \eqref{eq:rp-system} with $-\Delta v^\varepsilon$, we have
  \begin{equation*}
    \begin{aligned}
      \frac{1}{2}
      &\frac{d}{dt}\| \nabla v^\varepsilon \|_{L^2}^2 + \| \Lambda^{1+\alpha}v^\varepsilon \|_{L^2}^2\\
      &= z^{-1}\int_{\mathbb{T}^{3}} B(v^\varepsilon,v^\varepsilon)\cdot\Delta v^\varepsilon dx + z\int_{\mathbb{T}^{3}} \rho \nabla\Phi\cdot \Delta v^\varepsilon dx - z\int_{\mathbb{T}^{3}} f\cdot \Delta v^\varepsilon dx\\
      &\leq z^{-1}\| \nabla v^\varepsilon \|_{L^3}^3 + z\| \Delta v^\varepsilon \|_{L^2}
        \left( \| \rho \|_{L^2} \| \nabla\Phi \|_{L^\infty} + \| f \|_{L^2}
        \right)\\
      &\leq \frac{1}{4}\| \Lambda^{1+\alpha} v^\varepsilon \|_{L^2}^2 + Cz^{-2}(1+\| \Lambda^{\alpha}v^\varepsilon \|_{L^2}^2) \| \nabla v^\varepsilon \|_{L^2}^2\\
        &\quad+ C z\| \Lambda^{1+\alpha}v^\varepsilon \|_{L^2}
          \left(\| \rho \|_{L^2} \| \rho \|_{L^4} + \| f \|_{L^2}
          \right)\\
      &\leq \frac{1}{2}\| \Lambda^{1+\alpha} v^\varepsilon \|_{L^2}^2 + Cz^{-2}(1+\| \Lambda^{\alpha}v^\varepsilon \|_{L^2}^2) \| \nabla v^\varepsilon \|_{L^2}^2 + Cz^2\| \rho \|_{L^2}^2 \| \rho \|_{L^4}^2 + Cz^2\| f \|_{L^2}^2\\
      &\leq \frac{1}{2}\| \Lambda^{1+\alpha} v^\varepsilon \|_{L^2}^2 + Cz^{-2}(1+\| \Lambda^{\alpha}v^\varepsilon \|_{L^2}^2) \| \nabla v^\varepsilon \|_{L^2}^2 + Cz^2\| \rho \|_{L^2}^{5/2} \| \nabla\rho \|_{L^2}^{3/2}\\
      &\quad + Cz^2\| f \|_{L^2}^2\\
      &\leq \frac{1}{2}\| \Lambda^{1+\alpha} v^\varepsilon \|_{L^2}^2 + Cz^{-2}(1+\| \Lambda^{\alpha}v^\varepsilon \|_{L^2}^2) \| \nabla v^\varepsilon \|_{L^2}^2 + C(z^8\| \rho \|_{L^2}^{10} + \| \nabla\rho \|_{L^2}^2\\
      &\quad+ z^2\| f \|_{L^2}^2).
    \end{aligned}
  \end{equation*}

Thus, we obtain
\begin{equation}\label{eq:4.2.1-1}
\begin{aligned}
    &\frac{d}{dt}\|\nabla v^\varepsilon\|_{L^2}^2
    +\|\Lambda^{1+\alpha}v^\varepsilon\|_{L^2}^2\\
    &\quad\leq g_1(t)\|\nabla v^\varepsilon\|_{L^2}^2
    +C\left(z^8\|\rho\|_{L^2}^{10}
    +\|\nabla\rho\|_{L^2}^2
    +z^2\|f\|_{L^2}^2\right),
\end{aligned}
\end{equation}
where
\[
    g_1(t)=Cz^{-2}
    \left(1+\|\Lambda^\alpha v^\varepsilon(t)\|_{L^2}^2\right).
\]

Applying Gronwall's inequality on $[r,t]$, for
$r\in[-3,-2]$ and $t\in[-2,0]$, we obtain
\begin{align*}
\|\nabla v^\varepsilon(t)\|_{L^2}^2
&\leq e^{\int_r^t g_1(\xi)d\xi}
\left[\|\nabla v^\varepsilon(r)\|_{L^2}^2
+C\int_r^t\left(z^8(\xi,\omega)\|\rho(\xi)\|_{L^2}^{10}
+\|\nabla\rho(\xi)\|_{L^2}^2
+z^2(\xi,\omega)\|f\|_{L^2}^2\right)d\xi\right].
\end{align*}
Averaging $r$ over $[-3,-2]$ and using the preceding
uniform estimates, we have
\begin{align*}
\int_{-3}^0g_1(\xi)d\xi
&\leq CZ_{-2}^*(\omega)(3+J_2(\omega))=:r_3(\omega),\\
C\int_{-3}^0z^8(\xi,\omega)\|\rho(\xi)\|_{L^2}^{10}d\xi
&\leq 3CI_1^5Z_8^*(\omega)=:r_2(\omega),\\
C\int_{-3}^0z^2(\xi,\omega)\|f\|_{L^2}^2d\xi
&\leq 3CZ_2^*(\omega)\|f\|_{L^2}^2=:r_1(f,\omega).
\end{align*}
Consequently, the estimate
\[
  \|\nabla v^\varepsilon(t)\|_{L^2}^2
  \leq e^{r_3(\omega)}
  \bigl[J_2(\omega)+CJ_1+r_2(\omega)+r_1(f,\omega)\bigr]
  =:I_3(\omega)
\]
holds for every $t\in[-2,0]$.

Using \eqref{eq:4.16} and \eqref{eq:4.20}, we also obtain
\begin{equation}\label{eq:H1-concentration}
\begin{aligned}
    &\frac{d}{dt}\left(
    \|\nabla\rho\|_{L^2}^2
    +\|\nabla\sigma\|_{L^2}^2\right)+\|\Delta\rho\|_{L^2}^2
    +\|\Delta\sigma\|_{L^2}^2\\
    &\qquad\leq g_2(t)\left(
    \|\nabla\rho\|_{L^2}^2
    +\|\nabla\sigma\|_{L^2}^2\right),
\end{aligned}
\end{equation}
where
\[
    g_2(t)=C\left(1+z^{-4}(t,\omega)
    \|\nabla v^\varepsilon(t)\|_{L^2}^4
    +|\overline{\sigma}|^2
    +\|\nabla\rho(t)\|_{L^2}^2
    +\|\nabla\sigma(t)\|_{L^2}^2\right).
\]

For $t\in[-1,0]$, applying Gronwall's inequality on
$[r,t]$ and averaging $r\in[-2,-1]$ gives
\begin{align*}
\|\nabla\rho(t)\|_{L^2}^2+\|\nabla\sigma(t)\|_{L^2}^2
&\leq \exp\left(\int_{-2}^0g_2(\xi)d\xi\right)
\int_{-2}^{-1}\left(\|\nabla\rho(r)\|_{L^2}^2
+\|\nabla\sigma(r)\|_{L^2}^2\right)dr,\\
\int_{-2}^0g_2(\xi)d\xi
&\leq C\left(2+2Z_{-4}^*(\omega)I_3^2(\omega)
+2|\overline\sigma|^2+J_1\right)=:r_4(\omega).
\end{align*}
Thus, we may take
\[
 I_4(\omega)=e^{r_4(\omega)}J_1,
\]
and the $H^1$ estimates hold for all $t\in[-1,0]$.
\end{proof}

We also need the time-integrated dissipative estimate
at the $H^1$ level. Integrating \eqref{eq:4.2.1-1}
and \eqref{eq:H1-concentration} over $[-1,0]$,
and using the preceding uniform estimates, we obtain
\begin{equation}\label{eq:J3-H1-dissipation}
\begin{aligned}
    &\int_{-1}^0\Big(
    \|\Lambda^{1+\alpha}v^\varepsilon(t)\|_{L^2}^2
    +\|\Delta\rho(t)\|_{L^2}^2
    +\|\Delta\sigma(t)\|_{L^2}^2\Big)dt \leq J_3(\omega),
\end{aligned}
\end{equation}
where
\[
\begin{aligned}
J_3(\omega)=C\Big[
    &I_3(\omega)+I_4(\omega)\\
    &+Z_{-2}^*(\omega)(1+J_2(\omega))I_3(\omega)\\
    &+\left(1+Z_{-4}^*(\omega)I_3^2(\omega)
    +|\overline{\sigma}|^2+J_1\right)I_4(\omega)\\
    &+Z_8^*(\omega)I_1^5
    +J_1+Z_2^*(\omega)\|f\|_{L^2}^2
    \Big].
\end{aligned}
\]

\begin{lemma}\label{lem:H2-absorbing}
Suppose Hypothesis \ref{hyp:5.1} holds and
$f\in H^{2-\alpha}(\mathbb{T}^3)$.
For every $E>0$, there exists $t(\omega,E)\leq -3$
such that, whenever $|x(t_0)|<E$ and
$t_0\leq t(\omega,E)$, we have
\begin{align}
    &\|\Delta\rho(0,\omega,t_0,\rho_0)\|_{L^2}^2
    \leq I_6(\omega),\label{eq:H2-rho}\\
    &\|\Delta\sigma(0,\omega,t_0,\sigma_0)\|_{L^2}^2
    \leq I_6(\omega),\label{eq:H2-sigma}\\
    &\|\Delta v^\varepsilon
    (0,\omega,t_0,z(t_0,\omega)u_0)\|_{L^2}^2
    \leq I_5(\omega).\label{eq:H2-velocity}
\end{align}
Here $I_5(\omega)$ and $I_6(\omega)$ are positive
random bounds depending on the forcing, the prescribed
masses, and the noise path, but independent of the
initial data.
\end{lemma}
\begin{proof}
Taking the inner product of the first equation of system \eqref{eq:rp-system} with $\Lambda^4 v^\varepsilon$, we have
\begin{equation*}
\begin{aligned}
  \frac{1}{2}
  &\frac{d}{dt}\| \Delta v^\varepsilon \|_{L^2}^2 + \| \Lambda^{2+\alpha}v^\varepsilon \|_{L^2}^2\\
  &= -z^{-1}\int_{\mathbb{T}^{3}} B(v^\varepsilon,v^\varepsilon)\cdot\Lambda^4 v^\varepsilon dx - z\int_{\mathbb{T}^{3}} \rho \nabla\Phi\cdot \Lambda^4 v^\varepsilon dx + z\int_{\mathbb{T}^{3}} f\cdot \Lambda^4 v^\varepsilon dx\\
  &= E_1 + E_2 + E_3.
\end{aligned}
\end{equation*}

Applying the same methods used in \eqref{eq:F2} gives
\begin{align*}
E_1
    &\leq z^{-1} \| \Lambda^{2+\alpha} v^\varepsilon \|_{L^2}\| \Lambda^{2-\alpha} (v^\varepsilon\cdot\nabla v^\varepsilon) \|_{L^2} \\
    &\leq z^{-1} \| \Lambda^{2+\alpha} v^\varepsilon \|_{L^2} (\| v^\varepsilon \|_{L^\infty}\| \Lambda^{3-\alpha}v^\varepsilon \|_{L^2} + \| \Lambda^{2-\alpha}v^\varepsilon \|_{L^6}\| \nabla v^\varepsilon \|_{L^3})\\
    &\leq z^{-1} \| \Lambda^{2+\alpha} v^\varepsilon \|_{L^2} \|
    \Delta v^\varepsilon \|_{L^2} \| \Lambda^{1+\alpha} v^\varepsilon \|_{L^2}\\
    &\leq \frac12\| \Lambda^{2+\alpha} v^\varepsilon \|_{L^2}^2 + Cz^{-2}\|
    \Delta v^\varepsilon \|_{L^2}^2 \| \Lambda^{1+\alpha} v^\varepsilon \|_{L^2}^2,\\[6pt]
E_2
    &\leq z \| \Lambda^{2+\alpha} v^\varepsilon \|_{L^2}\| \Lambda^{2-\alpha} (\rho\nabla\Phi) \|_{L^2} \\
    &\leq z \| \Lambda^{2+\alpha} v^\varepsilon \|_{L^2} (\| \nabla\Phi \|_{L^\infty}\| \Lambda^{2-\alpha}\rho \|_{L^2} + \| \Lambda^{3-\alpha}\Phi \|_{L^6}\|  \rho \|_{L^3})\\
    &\leq z \| \Lambda^{2+\alpha} v^\varepsilon \|_{L^2} \|
    \Delta \rho \|_{L^2} \| \nabla\rho \|_{L^2}\\
    &\leq \frac14\| \Lambda^{2+\alpha} v^\varepsilon \|_{L^2}^2 + Cz^2\|
    \Delta \rho \|_{L^2}^2 \| \nabla\rho \|_{L^2}^2,\\[6pt]
E_3
    &\leq z \| \Lambda^{2+\alpha} v^\varepsilon \|_{L^2}\| \Lambda^{2-\alpha} f \|_{L^2} \\
    &\leq \frac14\| \Lambda^{2+\alpha} v^\varepsilon \|_{L^2}^2 + Cz^2\|
    \Lambda^{2-\alpha} f \|_{L^2}^2.
\end{align*}

Thus we obtain
\begin{equation}\label{eq:H2-velocity-differential}
\frac{d}{dt}\|\Delta v^\varepsilon\|_{L^2}^2
\leq g_3(t)\|\Delta v^\varepsilon\|_{L^2}^2
+Cz^2\left(\|\Delta\rho\|_{L^2}^2\|\nabla\rho\|_{L^2}^2
+\|\Lambda^{2-\alpha}f\|_{L^2}^2\right),
\end{equation}
where
\[
 g_3(t)=Cz^{-2}(t,\omega)
 \|\Lambda^{1+\alpha}v^\varepsilon(t)\|_{L^2}^2.
\]
Applying Gronwall's inequality on an arbitrary interval
$[\tau,0]\subset[-1,0]$, we obtain
\begin{align*}
\|\Delta v^\varepsilon(0)\|_{L^2}^2
&\leq e^{\int_\tau^0g_3(\xi)d\xi}
\Bigg[\|\Delta v^\varepsilon(\tau)\|_{L^2}^2
+C\int_\tau^0z^2(\xi,\omega)
\|\nabla\rho(\xi)\|_{L^2}^2
\|\Delta\rho(\xi)\|_{L^2}^2d\xi\\
&\qquad+C\int_\tau^0z^2(\xi,\omega)
\|\Lambda^{2-\alpha}f\|_{L^2}^2d\xi\Bigg].
\end{align*}
Integrating $\tau$ over $[-1,0]$ gives
\begin{align*}
\|\Delta v^\varepsilon(0)\|_{L^2}^2
&\leq e^{\int_{-1}^0g_3(\xi)d\xi}
\Bigg[\int_{-1}^0\|\Delta v^\varepsilon(\tau)\|_{L^2}^2d\tau
+C\int_{-1}^0z^2(\xi,\omega)
\|\nabla\rho(\xi)\|_{L^2}^2
\|\Delta\rho(\xi)\|_{L^2}^2d\xi\\
&\qquad+C\int_{-1}^0z^2(\xi,\omega)
\|\Lambda^{2-\alpha}f\|_{L^2}^2d\xi\Bigg].
\end{align*}

Since $\alpha\geq\frac54$, by Poincaré's inequality
and \eqref{eq:J3-H1-dissipation}, we have
\[
    \int_{-1}^0\|\Delta v^\varepsilon(t)\|_{L^2}^2dt
    \leq\int_{-1}^0
    \|\Lambda^{1+\alpha}v^\varepsilon(t)\|_{L^2}^2dt
    \leq J_3(\omega).
\]
By the preceding estimates, we have
\begin{align*}
\int_{-1}^0g_3(\xi)d\xi
&\leq CZ_{-2}^*(\omega)J_3(\omega)=:r_5(\omega),\\
C\int_{-1}^0z^2(\xi,\omega)
\|\nabla\rho(\xi)\|_{L^2}^2
\|\Delta\rho(\xi)\|_{L^2}^2d\xi
&\leq CZ_2^*(\omega)I_4(\omega)J_3(\omega)
=:r_6(\omega),\\
C\int_{-1}^0z^2(\xi,\omega)
\|\Lambda^{2-\alpha}f\|_{L^2}^2d\xi
&\leq CZ_2^*(\omega)\|\Lambda^{2-\alpha}f\|_{L^2}^2
=:r_7(\omega).
\end{align*}
Consequently,
\[
 \|\Delta v^\varepsilon(0)\|_{L^2}^2
 \leq e^{r_5(\omega)}
 \bigl[J_3(\omega)+r_6(\omega)+r_7(\omega)\bigr]
 =:I_5(\omega).
\]

Taking inner product of the last two equations of system \eqref{eq:rp-system} with $\Lambda^4\rho, \Lambda^4\sigma$, respectively, adding them up, one has
\begin{equation}\label{eq:H2-concentration}
  \begin{aligned}
    &\frac{1}{2}\frac{d}{dt}(\| \Delta\rho \|_{L^2}^2 + \| \Delta\sigma \|_{L^2}^2) + \| \Lambda^3\rho \|_{L^2}^2 + \| \Lambda^3\sigma \|_{L^2}^2\\
    &\leq -z^{-1}\int_{\mathbb{T}^{3}} (v^\varepsilon\cdot\nabla)\sigma \Lambda^4\sigma dx + \int_{\mathbb{T}^{3}} \nabla\cdot(\rho\nabla\Phi) \Lambda^4\sigma dx\\
    &\quad -z^{-1}\int_{\mathbb{T}^{3}} (v^\varepsilon\cdot\nabla)\rho \Lambda^4\rho dx + \int_{\mathbb{T}^{3}} \nabla\cdot(\sigma\nabla\Phi) \Lambda^4\rho dx\\
    &:= \sum_{i=4}^{7} E_i.
  \end{aligned}
\end{equation}

Applying the same methods used in \eqref{eq:F2} gives
\begin{align*}
E_4%
  &\leq z^{-1}\| \Lambda^3\sigma \|_{L^2} \| \nabla(v^\varepsilon\cdot\nabla\sigma) \|_{L^2}\\
  &\leq Cz^{-1}\| \Lambda^3\sigma \|_{L^2} \left(\| \nabla v^\varepsilon \|_{L^6} \| \nabla\sigma \|_{L^3} + \| \Delta\sigma \|_{L^2} \| v^\varepsilon \|_{L^\infty}\right)\\
  &\leq Cz^{-1}\| \Lambda^3\sigma \|_{L^2} \| \Delta v^\varepsilon \|_{L^2} \| \Delta\sigma \|_{L^2}\\
  &\leq \frac{1}{2}\| \Lambda^3\sigma \|_{L^2}^2 + Cz^{-2}\| \Delta v^\varepsilon \|_{L^2}^2 \| \Delta\sigma \|_{L^2}^2,\\[6pt]
E_5%
  &\leq \|\Lambda^3\sigma\|_{L^2}
  \|\Lambda\nabla\cdot(\rho\nabla\Phi)\|_{L^2}\\
  &\leq C\|\Lambda^3\sigma\|_{L^2}
  \left(
  \|\Delta\rho\|_{L^2}\|\nabla\Phi\|_{L^\infty}
  +\|\nabla\rho\|_{L^3}\|\nabla^2\Phi\|_{L^6}
  +\|\rho\|_{L^3}\|\nabla\Delta\Phi\|_{L^6}
  \right)\\
  &\leq C\|\Lambda^3\sigma\|_{L^2}
  \|\Delta\rho\|_{L^2}\|\nabla\rho\|_{L^2}\\
  &\leq \frac14\|\Lambda^3\sigma\|_{L^2}^2
  +C\|\nabla\rho\|_{L^2}^2\|\Delta\rho\|_{L^2}^2.
\end{align*}

Similarly, we can deduce the estimates for $E_6$ and $E_7$ with
\begin{equation*}
  \begin{aligned}
  E_6%
    &\leq \frac{1}{2}\| \Lambda^3\rho \|_{L^2}^2 + Cz^{-2}\| \Delta v^\varepsilon \|_{L^2}^2 \| \Delta\rho \|_{L^2}^2,\\[6pt]
  E_7%
      &\leq \frac14\|\Lambda^3\rho\|_{L^2}^2
      +C\|\nabla\rho\|_{L^2}^2\|\Delta\sigma\|_{L^2}^2+C(\|\nabla\sigma\|_{L^2}^2
      +|\overline{\sigma}|^2)\|\Delta\rho\|_{L^2}^2.
  \end{aligned}
\end{equation*}

Thus, we obtain
\begin{equation}\label{eq:H2-concentration-differential}
\begin{aligned}
    &\frac{d}{dt}
    \left(\|\Delta\rho\|_{L^2}^2
    +\|\Delta\sigma\|_{L^2}^2\right)
    +\frac12\left(\|\Lambda^3\rho\|_{L^2}^2
    +\|\Lambda^3\sigma\|_{L^2}^2\right)\\
    &\quad\leq g_4(t)
    \left(\|\Delta\rho\|_{L^2}^2
    +\|\Delta\sigma\|_{L^2}^2\right),
\end{aligned}
\end{equation}
where
\[
    g_4(t)=C\left(
    z^{-2}\|\Delta v^\varepsilon\|_{L^2}^2
    +\|\nabla\rho\|_{L^2}^2
    +\|\nabla\sigma\|_{L^2}^2
    +|\overline{\sigma}|^2
    \right).
\]
Applying Gronwall's inequality on $[\tau,0]$ and integrating
$\tau$ over $[-1,0]$, we obtain
\begin{align*}
&\|\Delta\rho(0)\|_{L^2}^2+\|\Delta\sigma(0)\|_{L^2}^2\\
&\leq e^{\int_{-1}^0g_4(\xi)d\xi}
\int_{-1}^0\left(\|\Delta\rho(\tau)\|_{L^2}^2
+\|\Delta\sigma(\tau)\|_{L^2}^2\right)d\tau.
\end{align*}
Since
\[
\int_{-1}^0g_4(\xi)d\xi
\leq C\left[Z_{-2}^*(\omega)J_3(\omega)
+J_1+|\overline\sigma|^2\right]=:r_8(\omega),
\]
we conclude that
\[
\|\Delta\rho(0)\|_{L^2}^2
+\|\Delta\sigma(0)\|_{L^2}^2
\leq e^{r_8(\omega)}J_3(\omega)=:I_6(\omega).
\]
This completes the proof.
\end{proof}

\begin{theorem}
The RDS associated with the SNPNS system
\eqref{eq:real-system} has a compact random attractor
in $H^1\times H^1\times H^1$ on the invariant phase
space of nonnegative concentrations with fixed mean.
\end{theorem}

\begin{proof}
By Lemma~\ref{lem:H2-absorbing}, every deterministic
bounded set in $H^1\times H^1\times H^1$ is eventually
pulled back into a random ball satisfying
\[
\begin{aligned}
&\|\Delta v^\varepsilon(0)\|_{L^2}^2
+\|\Delta\rho(0)\|_{L^2}^2
+\|\Delta\sigma(0)\|_{L^2}^2 \leq I_5(\omega)+I_6(\omega).
\end{aligned}
\]

Thus, the solutions eventually enter a random ball
bounded in $H^2\times H^2\times H^2$, where the fixed
spatial means are taken into account.

By the Rellich compactness theorem,
\[
H^2(\mathbb T^3)
\hookrightarrow\hookrightarrow
H^1(\mathbb T^3).
\]
Hence, the closure of this ball in
$H^1\times H^1\times H^1$ is compact and forms
a compact random absorbing set.

Together with the continuity of the RDS in
$H^1\times H^1\times H^1$, for a similar proof, we refer to \cite{Wang2026submitted}. Theorem~\ref{thm:compact-absorbing-set} implies the existence of a compact random attractor
in $H^1\times H^1\times H^1$.
This completes the proof.
\end{proof}

In what follows, we only consider the critical case
$\alpha=\frac54$, since the corresponding results for
$\alpha>\frac54$ follow from the same arguments due to
the stronger dissipation.

\begin{lemma}\label{lem:6.1}
Let $\alpha=\frac54$, $s > 1$ and
$f\in H^{s-\frac54}(\mathbb T^3)$.
Suppose that $x(t_0)\in H^s\times H^s\times H^s$
and $c_1(t_0),c_2(t_0)\geq0$.
For every $E>0$, there exists $t(\omega,E)\leq-3$
such that, whenever $|x(t_0)|<E$ and
$t_0\leq t(\omega,E)$, we have
\begin{align}
    &\|\Lambda^s\rho(t,\omega,t_0,\rho_0)\|_{L^2}^2
    \leq I_8(\omega),\\
    &\|\Lambda^s\sigma(t,\omega,t_0,\sigma_0)\|_{L^2}^2
    \leq I_8(\omega),\\
    &\|\Lambda^sv^\varepsilon
    (t,\omega,t_0,z(t_0,\omega)u_0)\|_{L^2}^2
    \leq I_7(\omega),
\end{align}
for all $t\in[-1,0]$.
Moreover,
\begin{align}
    &\int_{-1}^0
    \|\Lambda^{s+\frac54}v^\varepsilon(\xi)\|_{L^2}^2
    d\xi\leq J_4(\omega),\\
    &\int_{-1}^0
    \left(
    \|\Lambda^{s+1}\rho(\xi)\|_{L^2}^2
    +\|\Lambda^{s+1}\sigma(\xi)\|_{L^2}^2
    \right)d\xi\leq J_5(\omega),
\end{align}
where $I_7(\omega),I_8(\omega),J_4(\omega)$ and
$J_5(\omega)$ are positive random variables depending
on the forcing, the prescribed masses, $s$, and
the noise path, but independent of the initial data.
\end{lemma}
\begin{proof}
Write $Z_p^*(\omega)=\sup_{t\in[-3,0]}z^p(t,\omega)$.
For $\alpha=\frac54$, taking the inner product of
the first equation of system \eqref{eq:rp-system}
with $\Lambda^{2s}v^\varepsilon$, we obtain
\begin{equation}\label{eq:6.1.1:1}
  \begin{aligned}
    &\frac{1}{2}\frac{d}{dt}
    \|\Lambda^sv^\varepsilon\|_{L^2}^2
    +\|\Lambda^{s+\frac54}v^\varepsilon\|_{L^2}^2\\
    &=-z^{-1}\int_{\mathbb T^3}
    (v^\varepsilon\cdot\nabla)v^\varepsilon
    \cdot\Lambda^{2s}v^\varepsilon dx
    +z\int_{\mathbb T^3}
    f\cdot\Lambda^{2s}v^\varepsilon dx\\
    &\quad-z\int_{\mathbb T^3}
    \rho\nabla\Phi\cdot\Lambda^{2s}v^\varepsilon dx\\
    &:=G_1+G_2+G_3.
  \end{aligned}
\end{equation}

Applying the same methods used in \eqref{eq:F2} gives
\begin{align*}
G_1
    &\leq z^{-1}
    \|\Lambda^{s+\frac54}v^\varepsilon\|_{L^2}
    \|\Lambda^{s-\frac54}
    (v^\varepsilon\cdot\nabla v^\varepsilon)\|_{L^2}\\
    &\leq Cz^{-1}
    \|\Lambda^{s+\frac54}v^\varepsilon\|_{L^2}
    \left(
    \|\Lambda^{s-\frac54}v^\varepsilon\|_{L^{12}}
    \|\nabla v^\varepsilon\|_{L^{\frac{12}{5}}}
    +\|\Lambda^{s-\frac54}\nabla v^\varepsilon
    \|_{L^{\frac{12}{5}}}
    \|v^\varepsilon\|_{L^{12}}
    \right)\\
    &\leq Cz^{-1}
    \|\Lambda^{s+\frac54}v^\varepsilon\|_{L^2}
    \|\Lambda^sv^\varepsilon\|_{L^2}
    \|\Lambda^{\frac54}v^\varepsilon\|_{L^2}\\
    &\leq \frac14
    \|\Lambda^{s+\frac54}v^\varepsilon\|_{L^2}^2
    +Cz^{-2}
    \|\Lambda^{\frac54}v^\varepsilon\|_{L^2}^2
    \|\Lambda^sv^\varepsilon\|_{L^2}^2,\\[6pt]
G_2
    &\leq z
    \|\Lambda^{s+\frac54}v^\varepsilon\|_{L^2}
    \|\Lambda^{s-\frac54}f\|_{L^2}\\
    &\leq \frac18
    \|\Lambda^{s+\frac54}v^\varepsilon\|_{L^2}^2
    +Cz^2\|\Lambda^{s-\frac54}f\|_{L^2}^2,\\[6pt]
G_3
    &\leq z
    \|\Lambda^{s+\frac54}v^\varepsilon\|_{L^2}
    \|\Lambda^{s-\frac54}(\rho\nabla\Phi)\|_{L^2}\\
    &\leq Cz
    \|\Lambda^{s+\frac54}v^\varepsilon\|_{L^2}
    \left(
    \|\Lambda^{s-\frac54}\rho\|_{L^2}
    \|\nabla\Phi\|_{L^\infty}
    +\|\rho\|_{L^3}
    \|\Lambda^{s-\frac54}\nabla\Phi\|_{L^6}
    \right)\\
    &\leq Cz
    \|\Lambda^{s+\frac54}v^\varepsilon\|_{L^2}
    \|\Lambda^{s-\frac54}\rho\|_{L^2}
    \|\nabla\rho\|_{L^2}\\
    &\leq \frac18
    \|\Lambda^{s+\frac54}v^\varepsilon\|_{L^2}^2
    +Cz^2\|\Lambda^{s-1}\rho\|_{L^2}^2
    \|\nabla\rho\|_{L^2}^2.
\end{align*}

Substituting the estimates of $G_1$-$G_3$ into
\eqref{eq:6.1.1:1}, we obtain
\begin{equation}\label{eq:6.1.1:2}
  \begin{aligned}
    &\frac{d}{dt}\|\Lambda^sv^\varepsilon\|_{L^2}^2
    +\|\Lambda^{s+\frac54}v^\varepsilon\|_{L^2}^2\\
    &\leq Cz^{-2}
    \|\Lambda^{\frac54}v^\varepsilon\|_{L^2}^2
    \|\Lambda^sv^\varepsilon\|_{L^2}^2
    +Cz^2\left(
    \|\Lambda^{s-\frac54}f\|_{L^2}^2
    +\|\nabla\rho\|_{L^2}^2
    \|\Lambda^{s-1}\rho\|_{L^2}^2
    \right).
  \end{aligned}
\end{equation}

To prove the $H^s$ estimate, we assume that the
$H^{s-1}$ estimates and the corresponding dissipative
estimates hold on $[-1,0]$. By the time-shift property
of the cocycle, the same estimates hold on
$[-3,-2]$ and $[-2,-1]$ with the corresponding
shifted noise paths. Noting that
\[
    z(t,\omega)=z(k,\omega)
    z(t-k,\theta_k\omega),
    \qquad k\in\{-2,-1,0\},
\]
and absorbing the corresponding random factors into
the bounds, we conclude that there exists a random
variable $I_*(\omega)$ such that, for sufficiently
negative $t_0$,
\begin{equation*}
  \begin{aligned}
    &\sup_{t\in[-3,0]}
    \left(
    \|\Lambda^{s-1}v^\varepsilon(t)\|_{L^2}^2
    +\|\Lambda^{s-1}\sigma(t)\|_{L^2}^2
    +\|\Lambda^{s-1}\rho(t)\|_{L^2}^2
    \right)\\
    &\quad+\int_{-3}^0
    \left(
    \|\Lambda^{s+\frac14}v^\varepsilon(\xi)\|_{L^2}^2
    +\|\Lambda^s\sigma(\xi)\|_{L^2}^2
    +\|\Lambda^s\rho(\xi)\|_{L^2}^2
    \right)d\xi
    \leq I_*(\omega).
  \end{aligned}
\end{equation*}

Let
\[
    g_5(t)=Cz^{-2}(t,\omega)
    \|\Lambda^{\frac54}v^\varepsilon(t)\|_{L^2}^2,
\]
applying Gronwall's inequality on $[\tau,t]$,
for $\tau\in[-3,-2]$ and $t\in[-2,0]$, gives
\begin{align*}
    \|\Lambda^sv^\varepsilon(t)\|_{L^2}^2
    &\leq e^{\int_\tau^t g_5(\xi)d\xi}
    \left[\|\Lambda^sv^\varepsilon(\tau)\|_{L^2}^2
    +C\int_\tau^t z^2(\xi,\omega)
    \|\nabla\rho(\xi)\|_{L^2}^2
    \|\Lambda^{s-1}\rho(\xi)\|_{L^2}^2d\xi\right.\\
    &\quad\left.
    +C\int_\tau^t z^2(\xi,\omega)
    \|\Lambda^{s-\frac54}f\|_{L^2}^2d\xi
    \right].
\end{align*}
Then, integrating $\tau$ over $[-3,-2]$ yields
\begin{align*}
    \|\Lambda^sv^\varepsilon(t)\|_{L^2}^2
    &\leq e^{\int_{-3}^0g_5(\xi)d\xi}
    \left[\int_{-3}^{-2}
    \|\Lambda^sv^\varepsilon(\xi)\|_{L^2}^2d\xi\right.\\
    &\quad+C\int_{-3}^0z^2(\xi,\omega)
    \|\nabla\rho(\xi)\|_{L^2}^2
    \|\Lambda^{s-1}\rho(\xi)\|_{L^2}^2d\xi\\
    &\quad\left.
    +C\int_{-3}^0z^2(\xi,\omega)
    \|\Lambda^{s-\frac54}f\|_{L^2}^2d\xi
    \right].
\end{align*}

Since $s>1$, we have
\begin{align*}
    \int_{-3}^0g_5(\xi)d\xi
    &\leq CZ_{-2}^*(\omega)
    \int_{-3}^0
    \|\Lambda^{\frac54}v^\varepsilon(\xi)\|_{L^2}^2d\xi\\
    &\leq CZ_{-2}^*(\omega)I_*(\omega)\\
    &=:r_9(\omega),
\end{align*}
and
\begin{align*}
    C\int_{-3}^0z^2(\xi,\omega)
    \|\nabla\rho(\xi)\|_{L^2}^2
    \|\Lambda^{s-1}\rho(\xi)\|_{L^2}^2d\xi
    &\leq CZ_2^*(\omega)I_*(\omega)J_1\\
    &=:r_{10}(\omega).
\end{align*}
Moreover, by Poincaré's inequality,
\[
    \int_{-3}^{-2}
    \|\Lambda^sv^\varepsilon(\xi)\|_{L^2}^2d\xi
    \leq I_*(\omega).
\]
Thus,
\[
    I_7(\omega)=e^{r_9(\omega)}
    \left[r_{10}(\omega)+I_*(\omega)
    +3CZ_2^*(\omega)
    \|\Lambda^{s-\frac54}f\|_{L^2}^2\right],
\]
and the estimate
\[
    \|\Lambda^sv^\varepsilon(t)\|_{L^2}^2
    \leq I_7(\omega)
\]
holds for all $t\in[-2,0]$.

Integrating \eqref{eq:6.1.1:2} between $-1$ and $0$,
we get
\[
    \int_{-1}^0
    \|\Lambda^{s+\frac54}v^\varepsilon(\xi)\|_{L^2}^2d\xi
    \leq I_7(\omega)(1+r_9(\omega))
    +r_{10}(\omega)
    +CZ_2^*(\omega)\|\Lambda^{s-\frac54}f\|_{L^2}^2
    =:J_4(\omega).
\]

Taking the inner products of the equations for
$\rho$ and $\sigma$ in system \eqref{eq:rp-system}
with $\Lambda^{2s}\rho$ and $\Lambda^{2s}\sigma$,
respectively, adding them up, one has
\begin{equation}\label{eq:6.1.2}
  \begin{aligned}
    &\frac12\frac{d}{dt}
    \left(\|\Lambda^s\rho\|_{L^2}^2
    +\|\Lambda^s\sigma\|_{L^2}^2\right)
    +\|\Lambda^{s+1}\rho\|_{L^2}^2
    +\|\Lambda^{s+1}\sigma\|_{L^2}^2\\
    &\leq-z^{-1}\int_{\mathbb T^3}
    (v^\varepsilon\cdot\nabla)\sigma
    \Lambda^{2s}\sigma dx
    +\int_{\mathbb T^3}
    \nabla\cdot(\rho\nabla\Phi)
    \Lambda^{2s}\sigma dx\\
    &\quad-z^{-1}\int_{\mathbb T^3}
    (v^\varepsilon\cdot\nabla)\rho
    \Lambda^{2s}\rho dx
    +\int_{\mathbb T^3}
    \nabla\cdot(\sigma\nabla\Phi)
    \Lambda^{2s}\rho dx\\
    &:=\sum_{i=4}^7 G_i.
  \end{aligned}
\end{equation}

Applying the same methods used in \eqref{eq:F2} gives
\begin{align*}
G_4
    &\leq z^{-1}\|\Lambda^{s+1}\sigma\|_{L^2}
    \|\Lambda^{s-1}(v^\varepsilon\cdot\nabla\sigma)
    \|_{L^2}\\
    &\leq Cz^{-1}\|\Lambda^{s+1}\sigma\|_{L^2}
    \left(
    \|\Lambda^{s-1}v^\varepsilon\|_{L^6}
    \|\nabla\sigma\|_{L^3}
    +\|\Lambda^s\sigma\|_{L^2}
    \|v^\varepsilon\|_{L^\infty}
    \right)\\
    &\leq Cz^{-1}\|\Lambda^{s+1}\sigma\|_{L^2}
    \left(
    \|\Lambda^sv^\varepsilon\|_{L^2}
    \|\nabla\sigma\|_{L^2}^{\frac12}
    \|\Delta\sigma\|_{L^2}^{\frac12}\right.\\
    &\quad\left.
    +\|\Lambda^s\sigma\|_{L^2}
    \|v^\varepsilon\|_{L^2}^{\frac13}
    \|\Lambda^{\frac94}v^\varepsilon\|_{L^2}^{\frac23}
    \right)\\
    &\leq \frac14\|\Lambda^{s+1}\sigma\|_{L^2}^2
    +Cz^{-2}
    \left(\|\nabla\sigma\|_{L^2}^2
    +\|\Delta\sigma\|_{L^2}^2\right)
    \|\Lambda^sv^\varepsilon\|_{L^2}^2\\
    &\quad+Cz^{-2}
    \left(\|v^\varepsilon\|_{L^2}^2
    +\|\Lambda^{\frac94}v^\varepsilon\|_{L^2}^2\right)
    \|\Lambda^s\sigma\|_{L^2}^2,\\[6pt]
G_5
    &\leq \|\Lambda^{s+1}\sigma\|_{L^2}
    \|\Lambda^s(\rho\nabla\Phi)\|_{L^2}\\
    &\leq C\|\Lambda^{s+1}\sigma\|_{L^2}
    \left(
    \|\Lambda^s\rho\|_{L^2}\|\nabla\Phi\|_{L^\infty}
    +\|\rho\|_{L^3}
    \|\Lambda^s\nabla\Phi\|_{L^6}
    \right)\\
    &\leq C\|\Lambda^{s+1}\sigma\|_{L^2}
    \|\Lambda^s\rho\|_{L^2}
    \|\nabla\rho\|_{L^2}\\
    &\leq \frac14\|\Lambda^{s+1}\sigma\|_{L^2}^2
    +C\|\nabla\rho\|_{L^2}^2
    \|\Lambda^s\rho\|_{L^2}^2.
\end{align*}

Similarly, we can deduce the estimates for $G_6$
and $G_7$ with
\begin{align*}
G_6
    &\leq \frac14\|\Lambda^{s+1}\rho\|_{L^2}^2
    +Cz^{-2}
    \left(\|\nabla\rho\|_{L^2}^2
    +\|\Delta\rho\|_{L^2}^2\right)
    \|\Lambda^sv^\varepsilon\|_{L^2}^2\\
    &\quad+Cz^{-2}
    \left(\|v^\varepsilon\|_{L^2}^2
    +\|\Lambda^{\frac94}v^\varepsilon\|_{L^2}^2\right)
    \|\Lambda^s\rho\|_{L^2}^2,\\[6pt]
G_7
    &\leq \frac14\|\Lambda^{s+1}\rho\|_{L^2}^2
    +C\|\nabla\rho\|_{L^2}^2
    \|\Lambda^s\sigma\|_{L^2}^2\\
    &\quad+C\left(\|\nabla\sigma\|_{L^2}^2
    +|\overline{\sigma}|^2\right)
    \|\Lambda^s\rho\|_{L^2}^2.
\end{align*}

Substituting the estimates of $G_4$-$G_7$ into
\eqref{eq:6.1.2} gives
\begin{equation}\label{eq:6.1.3}
  \begin{aligned}
    &\frac{d}{dt}
    \left(\|\Lambda^s\rho\|_{L^2}^2
    +\|\Lambda^s\sigma\|_{L^2}^2\right)
    +\|\Lambda^{s+1}\rho\|_{L^2}^2
    +\|\Lambda^{s+1}\sigma\|_{L^2}^2\\
    &\leq Cz^{-2}
    \left(
    \|\nabla\rho\|_{L^2}^2
    +\|\Delta\rho\|_{L^2}^2
    +\|\nabla\sigma\|_{L^2}^2
    +\|\Delta\sigma\|_{L^2}^2
    \right)\|\Lambda^sv^\varepsilon\|_{L^2}^2\\
    &\quad+g_6(t)
    \left(\|\Lambda^s\sigma\|_{L^2}^2
    +\|\Lambda^s\rho\|_{L^2}^2\right),
  \end{aligned}
\end{equation}
where
\[
\begin{aligned}
    g_6(t)=C\Big(
    &z^{-2}(t,\omega)\|v^\varepsilon(t)\|_{L^2}^2
    +z^{-2}(t,\omega)
    \|\Lambda^{\frac94}v^\varepsilon(t)\|_{L^2}^2\\
    &+\|\nabla\rho(t)\|_{L^2}^2
    +\|\nabla\sigma(t)\|_{L^2}^2
    +|\overline{\sigma}|^2
    \Big).
\end{aligned}
\]

Applying Gronwall's inequality on $[\tau,t]$,
for $\tau\in[-2,-1]$ and $t\in[-1,0]$,
and averaging $\tau$ over $[-2,-1]$ yields
\begin{align*}
    &\|\Lambda^s\rho(t)\|_{L^2}^2
    +\|\Lambda^s\sigma(t)\|_{L^2}^2\\
    &\leq
    \exp\left(\int_{-2}^0g_6(\xi)d\xi\right)
    \Bigg[\int_{-2}^{-1}
    \left(\|\Lambda^s\rho(\xi)\|_{L^2}^2
    +\|\Lambda^s\sigma(\xi)\|_{L^2}^2\right)d\xi\\
    &\qquad+C\int_{-2}^0z^{-2}(\xi,\omega)
    \left(
    \|\nabla\rho(\xi)\|_{L^2}^2
    +\|\Delta\rho(\xi)\|_{L^2}^2
    +\|\nabla\sigma(\xi)\|_{L^2}^2
    +\|\Delta\sigma(\xi)\|_{L^2}^2
    \right)
    \|\Lambda^sv^\varepsilon(\xi)\|_{L^2}^2d\xi
    \Bigg].
\end{align*}

Since $s\geq2$, by Poincaré's inequality and
the preceding estimates, we have
\begin{align*}
    \int_{-2}^0g_6(\xi)d\xi
    &\leq C\Big[
    Z_{-2}^*(\omega)
    \left(2I_2(\omega)+I_*(\omega)\right)
    +J_1+2|\overline{\sigma}|^2
    \Big]\\
    &=:r_{11}(\omega).
\end{align*}
Since $\|\Lambda^sv^\varepsilon(t)\|_{L^2}^2
\leq I_7(\omega)$ for all $t\in[-2,0]$,
we also obtain
\begin{align*}
    C\int_{-2}^0z^{-2}(\xi,\omega)
    &\left(
    \|\nabla\rho(\xi)\|_{L^2}^2
    +\|\Delta\rho(\xi)\|_{L^2}^2
    +\|\nabla\sigma(\xi)\|_{L^2}^2
    +\|\Delta\sigma(\xi)\|_{L^2}^2
    \right)
    \|\Lambda^sv^\varepsilon(\xi)\|_{L^2}^2d\xi\\
    &\leq CZ_{-2}^*(\omega)
    \left(J_1+I_*(\omega)\right)I_7(\omega)\\
    &=:r_{12}(\omega).
\end{align*}
Thus,
\[
    I_8(\omega)=e^{r_{11}(\omega)}
    \left[r_{12}(\omega)+I_*(\omega)\right],
\]
and
\[
    \|\Lambda^s\rho(t)\|_{L^2}^2
    +\|\Lambda^s\sigma(t)\|_{L^2}^2
    \leq I_8(\omega)
\]
for all $t\in[-1,0]$.

Integrating \eqref{eq:6.1.3} over $[-1,0]$
and using the uniform $H^s$ bounds, we also obtain
\[
\begin{aligned}
    &\int_{-1}^0
    \left(\|\Lambda^{s+1}\rho(t)\|_{L^2}^2
    +\|\Lambda^{s+1}\sigma(t)\|_{L^2}^2\right)dt\\
    &\quad\leq J_5(\omega),
\end{aligned}
\]
where
\[
    J_5(\omega)=C\left[
    I_8(\omega)+r_{12}(\omega)
    +r_{11}(\omega)I_8(\omega)
    \right].
\]

Taking $s=2$ from the preceding estimates and using
the estimates $H^1$, we obtain the corresponding
estimates $H^2$ and the dissipative estimates integrated with time
 on $[-1,0]$. By interpolation, the estimates
also hold for $1<s<2$. Thus, by induction, we obtain
the desired estimates for every $s > 1$.
This completes the proof.
\end{proof}

\begin{lemma}\label{lem:6.2}
  Let $x(t_0)\in H^s\times H^s\times H^s, s>1$ and suppose that $c_1,c_2(t_0)\geq 0$ holds with $|x(t_0)|<E$ for every $E > 0$, the semigroup $\{ S(t) \}_{t\geq 0}$ is continuous on $H^{s}\times H^{s}\times H^{s}$.
\end{lemma}
\begin{proof}
The proof follows along the same lines as that for the deterministic system, with minor modifications to account for the random coefficients, see in \cite{Wang2026submitted}. Thus, we omit the details.
\end{proof}

\begin{lemma}\label{lem:Hsplus1}
Let $\alpha=\frac54$, $s>1$ and
$f\in H^{s-\frac14}(\mathbb T^3)$.
Suppose that $x(t_0)\in H^s\times H^s\times H^s$
and $c_1(t_0),c_2(t_0)\geq0$.
For every $E>0$, there exists $t(\omega,E)\leq-3$
such that, whenever $|x(t_0)|<E$ and
$t_0\leq t(\omega,E)$, we have
\[
\begin{aligned}
    &\|\Lambda^{s+1}v^\varepsilon(0)\|_{L^2}^2
    +\|\Lambda^{s+1}\rho(0)\|_{L^2}^2
    +\|\Lambda^{s+1}\sigma(0)\|_{L^2}^2 \leq I_9(\omega),
\end{aligned}
\]
where $I_9(\omega)$ is a positive random variable
depending on the forcing, the prescribed masses, $s$,
and the noise path, but independent of the initial data.
\end{lemma}
\begin{proof}
    For $\alpha=\frac{5}{4}$, taking the inner product of the first equation of system \eqref{eq:rp-system} with $\Lambda^{2s+2} v^{\varepsilon}$, we obtain
\begin{equation}\label{eq:6.3:1}
  \begin{aligned}
    \frac12\frac{d}{dt}\|\Lambda^{s+1}v^{\varepsilon}\|_{L^2}^2 + \|\Lambda^{s+\frac94}v^{\varepsilon}\|_{L^2}^2
    &=-z^{-1}\int_{\mathbb T^3} (v^{\varepsilon}\cdot\nabla)v^{\varepsilon}\cdot\Lambda^{2s+2}v^{\varepsilon}\,dx\\
    &\quad+z\int_{\mathbb T^3} f\cdot\Lambda^{2s+2}v^{\varepsilon}\,dx\\
    &\quad-z\int_{\mathbb T^3} \rho\nabla\Phi\cdot\Lambda^{2s+2}v^{\varepsilon}\,dx\\
    &=:G_8+G_9+G_{10}.
  \end{aligned}
\end{equation}

By the fractional product, Sobolev embeddings, and Young's inequality,
\begin{align*}
G_8
  &\leq z^{-1}\|\Lambda^{s+\frac94}v^{\varepsilon}\|_{L^2} \|\Lambda^{s-\frac14}(v^{\varepsilon}\cdot\nabla v^{\varepsilon})\|_{L^2}\\
  &\leq Cz^{-1}\|\Lambda^{s+\frac94}v^{\varepsilon}\|_{L^2}
    \left(
      \|\Lambda^{s-\frac14}v^{\varepsilon}\|_{L^{12}} \|\nabla v^{\varepsilon}\|_{L^{\frac{12}{5}}}
      + \|v^{\varepsilon}\|_{L^{12}} \|\Lambda^{s-\frac14}\nabla v^{\varepsilon}\|_{L^{\frac{12}{5}}}
    \right)\\
  &\leq Cz^{-1}\|\Lambda^{s+\frac94}v^{\varepsilon}\|_{L^2} \|\Lambda^{s+1}v^{\varepsilon}\|_{L^2}
    \|\Lambda^{\frac54}v^{\varepsilon}\|_{L^2}\\
  &\leq \frac14\|\Lambda^{s+\frac94}v^{\varepsilon}\|_{L^2}^2
    +Cz^{-2}\|\Lambda^{\frac54}v^{\varepsilon}\|_{L^2}^2 \|\Lambda^{s+1}v^{\varepsilon}\|_{L^2}^2,\\[6pt]
G_9
  &\leq z\|\Lambda^{s+\frac94}v^{\varepsilon}\|_{L^2} \|\Lambda^{s-\frac14}f\|_{L^2}\\
  &\leq \frac18\|\Lambda^{s+\frac94}v^{\varepsilon}\|_{L^2}^2
    +Cz^2\|\Lambda^{s-\frac14}f\|_{L^2}^2.
\end{align*}

Using $-\Delta\Phi=\rho$ and elliptic regularity, we also have
\begin{align*}
G_{10}
  &\leq
    z\|\Lambda^{s+\frac94}v^{\varepsilon}\|_{L^2}\|\Lambda^{s-\frac14}(\rho\nabla\Phi)\|_{L^2}\\
  &\leq
    Cz\|\Lambda^{s+\frac94}v^{\varepsilon}\|_{L^2}
    \left(
      \|\Lambda^{s-\frac14}\rho\|_{L^2}
      \|\nabla\Phi\|_{L^\infty}+\|\rho\|_{L^3}
      \|\Lambda^{s-\frac14}\nabla\Phi\|_{L^6}
    \right)\\
  &\leq
    Cz\|\Lambda^{s+\frac94}v^{\varepsilon}\|_{L^2}
    \|\Lambda^{s-\frac14}\rho\|_{L^2}\|\nabla\rho\|_{L^2}\\
  &\leq
    \frac18\|\Lambda^{s+\frac94}v^{\varepsilon}\|_{L^2}^2
    +Cz^2\| \nabla\rho\|_{L^2}^2\|\Lambda^s\rho\|_{L^2}^2.
\end{align*}
Consequently, \eqref{eq:6.3:1} yields
\begin{equation}\label{eq:6.3:velocity}
\begin{aligned}
  \frac{d}{dt}\|\Lambda^{s+1}v^{\varepsilon}\|_{L^2}^2+\|\Lambda^{s+\frac94}v^{\varepsilon}\|_{L^2}^2
  &\leq
    Cz^{-2}\|\Lambda^{\frac54}v^{\varepsilon}\|_{L^2}^2\|\Lambda^{s+1}v^{\varepsilon}\|_{L^2}^2\\
  &\quad+
    Cz^2(\|\Lambda^{s-\frac14}f\|_{L^2}^2
    +\| \nabla\rho\|_{L^2}^2\|\Lambda^s\rho\|_{L^2}^2).
\end{aligned}
\end{equation}

Next, taking the inner products of the $\rho$ and $\sigma$
equations with $\Lambda^{2s+2}\rho$ and
$\Lambda^{2s+2}\sigma$, respectively, and adding them gives
\begin{equation}\label{eq:6.3:concentration}
\begin{aligned}
&\frac12\frac{d}{dt}
\left(
\|\Lambda^{s+1}\rho\|_{L^2}^2
+\|\Lambda^{s+1}\sigma\|_{L^2}^2
\right)
+\|\Lambda^{s+2}\rho\|_{L^2}^2
+\|\Lambda^{s+2}\sigma\|_{L^2}^2\\
&=-z^{-1}\int_{\mathbb T^3}
(v^{\varepsilon}\cdot\nabla)\rho\,\Lambda^{2s+2}\rho\,dx
+\int_{\mathbb T^3}
\nabla\cdot(\sigma\nabla\Phi)\,
\Lambda^{2s+2}\rho\,dx\\
&\quad-z^{-1}\int_{\mathbb T^3}
(v^{\varepsilon}\cdot\nabla)\sigma\,\Lambda^{2s+2}\sigma\,dx
+\int_{\mathbb T^3}
\nabla\cdot(\rho\nabla\Phi)\,
\Lambda^{2s+2}\sigma\,dx\\
&=:G_{11}+G_{12}+G_{13}+G_{14}.
\end{aligned}
\end{equation}

For the first term, we have
\begin{align*}
G_{11}
&\leq
    z^{-1}\|\Lambda^{s+2}\rho\|_{L^2}
\|\Lambda^s(v^{\varepsilon}\cdot\nabla\rho)\|_{L^2}\\
&\leq
    Cz^{-1}\|\Lambda^{s+2}\rho\|_{L^2}
    \left(
        \|\Lambda^s v^{\varepsilon}\|_{L^6}\|\nabla\rho\|_{L^3}
        +\|v^{\varepsilon}\|_{L^\infty}\|\Lambda^{s+1}\rho\|_{L^2}
    \right)\\
&\leq
    Cz^{-1}\|\Lambda^{s+2}\rho\|_{L^2}
    \left(
    \|\Lambda^{s+1}v^{\varepsilon}\|_{L^2}\| \Delta\rho\|_{L^2}
    +\| \Delta v^{\varepsilon}\|_{L^2}\|\Lambda^{s+1}\rho\|_{L^2}
    \right)\\
&\leq
    \frac14\|\Lambda^{s+2}\rho\|_{L^2}^2
    +Cz^{-2}(\| \Delta\rho\|_{L^2}^2\|\Lambda^{s+1}v^{\varepsilon}\|_{L^2}^2
    +\| \Delta v^{\varepsilon} \|_{L^2}^2\|\Lambda^{s+1}\rho\|_{L^2}^2).
\end{align*}
Similarly,
\[
  G_{13}\leq
    \frac14\|\Lambda^{s+2}\sigma\|_{L^2}^2+Cz^{-2}(\| \Delta\sigma\|_{L^2}^2\|\Lambda^{s+1}v^{\varepsilon}\|_{L^2}^2+\|\Delta v^{\varepsilon}\|_{L^2}^2\|\Lambda^{s+1}\sigma\|_{L^2}^2).
\]

For the second terms, elliptic regularity gives
\begin{align*}
G_{12}
  &\leq
    \|\Lambda^{s+2}\rho\|_{L^2}\|\Lambda^{s+1}(\sigma\nabla\Phi)\|_{L^2}\\
  &\leq
    C\|\Lambda^{s+2}\rho\|_{L^2}
    \left(
      \|\Lambda^{s+1}\sigma\|_{L^2}\|\nabla\Phi\|_{L^\infty}
      +\|\sigma\|_{L^3}\|\Lambda^{s+1}\nabla\Phi\|_{L^6}
    \right)\\
  &\leq
    C\|\Lambda^{s+2}\rho\|_{L^2}
      \left(
        \|\Lambda^{s+1}\sigma\|_{L^2}\|\nabla\rho\|_{L^2}
        +(\|\nabla\sigma\|_{L^2}+|\overline\sigma|)
        \|\Lambda^{s+1}\rho\|_{L^2}
    \right)\\
  &\leq
    \frac14\|\Lambda^{s+2}\rho\|_{L^2}^2
      +C\| \nabla\rho\|_{L^2}^2\|\Lambda^{s+1}\sigma\|_{L^2}^2
      +C(\| \nabla\sigma\|_{L^2}^2+|\overline\sigma|^2)
      \|\Lambda^{s+1}\rho\|_{L^2}^2.
\end{align*}
Likewise,
\[
G_{14}\leq
\frac14\|\Lambda^{s+2}\sigma\|_{L^2}^2
+C\|\nabla\rho\|_{L^2}^2\|\Lambda^{s+1}\rho\|_{L^2}^2.
\]

Substituting these estimates into
\eqref{eq:6.3:concentration}, we obtain
\begin{equation}\label{eq:6.3:rho-sigma}
\begin{aligned}
  &\frac{d}{dt}
    \left(
      \|\Lambda^{s+1}\rho\|_{L^2}^2+\|\Lambda^{s+1}\sigma\|_{L^2}^2
    \right)
    +\|\Lambda^{s+2}\rho\|_{L^2}^2+\|\Lambda^{s+2}\sigma\|_{L^2}^2\\
  &\leq
    Cz^{-2}\left(\| \Delta\rho\|_{L^2}^2+\|\Delta\sigma\|_{L^2}^2\right)
      \|\Lambda^{s+1}v^{\varepsilon}\|_{L^2}^2\\
  &\quad+
    C\left(
      z^{-2}\|\Delta v^{\varepsilon}\|_{L^2}^2+\|\nabla\rho\|_{L^2}^2+\|\nabla\sigma\|_{L^2}^2+|\overline\sigma|^2
      \right)
    \left(
      \|\Lambda^{s+1}\rho\|_{L^2}^2+\|\Lambda^{s+1}\sigma\|_{L^2}^2
    \right).
\end{aligned}
\end{equation}

Define
\[
Y(t)=\|\Lambda^{s+1}v^\varepsilon(t)\|_{L^2}^2
+\|\Lambda^{s+1}\rho(t)\|_{L^2}^2
+\|\Lambda^{s+1}\sigma(t)\|_{L^2}^2
\]
and
\[
\begin{aligned}
g_7(t)=C\Big[&z^{-2}(t,\omega)\big(
\|\Lambda^{\frac54}v^\varepsilon(t)\|_{L^2}^2
+\|\Delta v^\varepsilon(t)\|_{L^2}^2
+\|\Delta\rho(t)\|_{L^2}^2
+\|\Delta\sigma(t)\|_{L^2}^2\big)\\
&+\|\nabla\rho(t)\|_{L^2}^2
+\|\nabla\sigma(t)\|_{L^2}^2
+|\overline\sigma|^2\Big].
\end{aligned}
\]
Combining \eqref{eq:6.3:velocity} and
\eqref{eq:6.3:rho-sigma} therefore gives
\begin{equation}\label{eq:Hsplus1-differential}
Y'(t)\leq g_7(t)Y(t)+Cz^2(t,\omega)
\left(\|\Lambda^{s-\frac14}f\|_{L^2}^2
+\|\nabla\rho(t)\|_{L^2}^2
\|\Lambda^s\rho(t)\|_{L^2}^2\right).
\end{equation}

By the preceding uniform estimates, we have
\begin{align*}
    \int_{-1}^0g_7(t)dt
    &\leq C\Big[
    Z_{-2}^*(\omega)\left(J_2(\omega)+J_3(\omega)\right)
    +J_1+|\overline{\sigma}|^2
    \Big]
    =:r_{13}(\omega),\\
    \int_{-1}^0Y(t)dt
    &\leq J_4(\omega)+J_5(\omega)
    =:r_{14}(\omega),\\
    C\int_{-1}^0z^2(t,\omega)
    &\left(\|\Lambda^{s-\frac14}f\|_{L^2}^2
    +\|\nabla\rho(t)\|_{L^2}^2
    \|\Lambda^s\rho(t)\|_{L^2}^2\right)dt\\
    &\leq CZ_2^*(\omega)
    \left[\|\Lambda^{s-\frac14}f\|_{L^2}^2
    +I_4(\omega)J_5(\omega)\right]
    =:r_{15}(\omega).
\end{align*}
Here we used the continuous embedding of the velocity
$H^{s+\frac54}$ dissipation space into $H^{s+1}$,
and the bound for the $H^{s+1}$ concentration dissipation
integral.

Applying Gronwall's inequality to
\eqref{eq:Hsplus1-differential} on $[\tau,0]$, and then
integrating $\tau$ over $[-1,0]$, we obtain
\begin{align*}
Y(0)
&\leq
\exp\left(\int_{-1}^0g_7(t)dt\right)
\left[\int_{-1}^0Y(t)dt
+C\int_{-1}^0z^2(t,\omega)
\left(\|\Lambda^{s-\frac14}f\|_{L^2}^2
+\|\nabla\rho(t)\|_{L^2}^2
\|\Lambda^s\rho(t)\|_{L^2}^2\right)dt\right]\\
&\leq e^{r_{13}(\omega)}
\left[r_{14}(\omega)+r_{15}(\omega)\right]
=:I_9(\omega).
\end{align*}
This completes the proof.
\end{proof}
\begin{theorem}
The RDS associated with the SNPNS system
\eqref{eq:real-system} has a compact random attractor
in $H^s\times H^s\times H^s$ on the invariant phase
space of nonnegative concentrations with fixed mean.
\end{theorem}

\begin{proof}
By Lemma~\ref{lem:Hsplus1}, every deterministic
bounded set in $H^s\times H^s\times H^s$ is eventually
pulled back into a random ball satisfying
\[
\begin{aligned}
&\|\Lambda^{s+1}v^\varepsilon(0)\|_{L^2}^2
+\|\Lambda^{s+1}\rho(0)\|_{L^2}^2+\|\Lambda^{s+1}\sigma(0)\|_{L^2}^2
\leq I_9(\omega).
\end{aligned}
\]
Thus, the solutions eventually enter a random ball
bounded in $H^{s+1}\times H^{s+1}\times H^{s+1}$,
where the fixed spatial mean are taken into account.

By the Rellich compactness theorem,
\[
H^{s+1}(\mathbb T^3)
\hookrightarrow\hookrightarrow
H^s(\mathbb T^3).
\]
Hence, the closure of this ball in
$H^s\times H^s\times H^s$ is compact and forms
a compact random absorbing set.

Together with the continuity of the RDS in
$H^s\times H^s\times H^s$, established in
Lemma~\ref{lem:6.2},
Theorem~\ref{thm:compact-absorbing-set} implies
the existence of a compact random attractor
in $H^s\times H^s\times H^s$.
This completes the proof.
\end{proof}

\section{Upper Semicontinuity of Random Attractors}
In this section, we investigate the asymptotic behavior of the random attractors associated with system \eqref{eq:rp-system} as $\varepsilon\to0$, with particular emphasis on their upper semicontinuity. Following the preceding higher-order estimates, we apply the standard abstract criterion for upper semicontinuity and the convergence of solutions established below. For more details we refer to \cite{Wang2014sd}.

\begin{theorem}\label{thm:6.1}
Assume that \(X\) is a Banach space, and \(\varphi\) is a dynamical system on \(X\).
For a fixed \(\varepsilon > 0\), let \(\varphi_\varepsilon\) be a RDS defined over a metric system \((\Omega, \mathcal{F}, P, (\theta_t)_{t\in\mathbb{R}})\).
Suppose that the following three conditions hold:
\begin{itemize}
    \item[(1)] For \(P\)-almost every \(\omega \in \Omega\) and any \(t \ge 0\), whenever sequences \(\varepsilon_n \to 0\) and \(x_n \to x\) in \(X\), we have:
    \begin{equation}
    \lim_{n\to\infty} \varphi_{\varepsilon_n}(t, \omega)x_n = \varphi(t)x.
    \end{equation}

    \item[(2)] Let \(\mathcal{D}\) be a collection of subsets of \(X\), and let \(\mathscr{A}_0\) denote the global attractor of \(\varphi\) in \(X\). Suppose that \(\varphi_\varepsilon\) admits a random attractor \(\mathscr{A}_\varepsilon = \{\mathscr{A}_\varepsilon(\omega)\}_{\omega\in\Omega} \in \mathcal{D}\) and a random absorbing set \(\mathcal{K}_\varepsilon = \{\mathcal{K}_\varepsilon(\omega)\}_{\omega\in\Omega} \in \mathcal{D}\), such that for a deterministic positive constant \(c\), and for \(P\)-a.e. \(\omega \in \Omega\),
    \begin{equation}
    \limsup_{\varepsilon\to 0}\|\mathcal{K}_\varepsilon(\omega)\|_X \le c.
    \end{equation}

    \item[(3)] There exists an \(\varepsilon_0 > 0\) such that for \(P\)-a.e. \(\omega \in \Omega\),
    \begin{equation}
    \bigcup_{0<\varepsilon\le\varepsilon_0} \mathscr{A}_\varepsilon(\omega) \quad \text{is precompact in } X.
    \end{equation}
\end{itemize}

Then, \(\mathscr{A}_\varepsilon\) is called upper semi-continuous, which means that for \(P\)-a.e. \(\omega \in \Omega\),
\[
\mathrm{dist}_X(\mathscr{A}_\varepsilon(\omega), \mathscr{A}_0) \to 0 \quad \text{as } \varepsilon \to 0.
\]

Here, \(\mathrm{dist}_X(\cdot,\cdot)\) stands for the Hausdorff semi-distance defined by
\[
\mathrm{dist}_X(A, B) = \sup_{a\in A} \inf_{b\in B} d(a, b),
\]
where \(A, B \subset X\) are nonempty sets in a metric space \((X, d)\).
\end{theorem}

\begin{theorem}\label{thm:6.2}
For $0<\varepsilon\leq1$, let $(u,\rho,\sigma)$ be the
solution of the deterministic system obtained from
\eqref{eq:rp-system} by setting $z\equiv1$, and let
$(v^\varepsilon,\rho^\varepsilon,\sigma^\varepsilon)$
be the solution of system \eqref{eq:rp-system}.
Then, under the assumptions of Lemma \ref{lem:6.1},
for every $\omega\in\Omega$ and $t>0$,
\[
\lim_{\varepsilon\to0}
\left(
\|\Lambda^s(v^\varepsilon(t)-u(t))\|_{L^2}^2
+\|\Lambda^s(\rho^\varepsilon(t)-\rho(t))\|_{L^2}^2
+\|\Lambda^s(\sigma^\varepsilon(t)-\sigma(t))\|_{L^2}^2
\right)=0.
\]
Suppose that the initial data belong to the same invariant
phase space and
\[
(v_0^\varepsilon,\rho_0^\varepsilon,\sigma_0^\varepsilon)
\to(u_0,\rho_0,\sigma_0)
\quad\text{in } H^s\times H^s\times H^s
\quad\text{as } \varepsilon\to0.
\]
\end{theorem}

\begin{proof}
Let
\[
y^\varepsilon=v^\varepsilon-u,\quad
q^\varepsilon=\rho^\varepsilon-\rho,\quad
r^\varepsilon=\sigma^\varepsilon-\sigma,\quad
\psi^\varepsilon=\Phi^\varepsilon-\Phi.
\]
Since the spatial means of the ionic concentrations
are conserved, we have
$\overline{q^\varepsilon}=\overline{r^\varepsilon}=0$.
Subtracting the deterministic system from
system \eqref{eq:rp-system}, we obtain
\begin{equation}\label{sys:difference}
\begin{cases}
\begin{aligned}
\partial_t y^\varepsilon+\Lambda^{\frac52}y^\varepsilon
&=-z^{-1}B(v^\varepsilon,v^\varepsilon)+B(u,u)
-z\mathbb P(q^\varepsilon\nabla\Phi^\varepsilon
+\rho\nabla\psi^\varepsilon)\\
&\quad+(1-z)\mathbb P(\rho\nabla\Phi)+(z-1)f,
\end{aligned}\\[6pt]
\begin{aligned}
\partial_t q^\varepsilon-\Delta q^\varepsilon
&=-z^{-1}(v^\varepsilon\cdot\nabla)q^\varepsilon
-z^{-1}(y^\varepsilon\cdot\nabla)\rho
+(1-z^{-1})(u\cdot\nabla)\rho\\
&\quad+\nabla\cdot(r^\varepsilon\nabla\Phi^\varepsilon
+\sigma\nabla\psi^\varepsilon),
\end{aligned}\\[6pt]
\begin{aligned}
\partial_t r^\varepsilon-\Delta r^\varepsilon
&=-z^{-1}(v^\varepsilon\cdot\nabla)r^\varepsilon
-z^{-1}(y^\varepsilon\cdot\nabla)\sigma
+(1-z^{-1})(u\cdot\nabla)\sigma\\
&\quad+\nabla\cdot(q^\varepsilon\nabla\Phi^\varepsilon
+\rho\nabla\psi^\varepsilon),
\end{aligned}\\[6pt]
-\Delta\psi^\varepsilon=q^\varepsilon.
\end{cases}
\end{equation}

Taking the inner product of the first equation in
\eqref{sys:difference} with $\Lambda^{2s}y^\varepsilon$,
we obtain
\begin{equation}\label{eq:usc-energy}
\begin{aligned}
&\frac12\frac{d}{dt}\|\Lambda^s y^\varepsilon\|_{L^2}^2
+\|\Lambda^{s+\frac54}y^\varepsilon\|_{L^2}^2\\
&=-z^{-1}b(y^\varepsilon,v^\varepsilon,\Lambda^{2s}y^\varepsilon)
-z^{-1}b(u,y^\varepsilon,\Lambda^{2s}y^\varepsilon)\\
&\quad+(1-z^{-1})b(u,u,\Lambda^{2s}y^\varepsilon)
-z\int_{\mathbb T^3}
(q^\varepsilon\nabla\Phi^\varepsilon+\rho\nabla\psi^\varepsilon)
\cdot\Lambda^{2s}y^\varepsilon\,dx\\
&\quad+(1-z)\int_{\mathbb T^3}\rho\nabla\Phi
\cdot\Lambda^{2s}y^\varepsilon\,dx
+(z-1)\int_{\mathbb T^3}f\cdot\Lambda^{2s}y^\varepsilon\,dx.
\end{aligned}
\end{equation}

Applying H\"older's inequality, Poincar\'e's inequality,
the fractional product inequality, Sobolev embedding
and Young's inequality, we estimate
\begin{align*}
z^{-1}|b(y^\varepsilon,v^\varepsilon,\Lambda^{2s}y^\varepsilon)|
&\leq z^{-1}
\|\Lambda^{s-\frac54}(y^\varepsilon\cdot\nabla v^\varepsilon)\|_{L^2}
\|\Lambda^{s+\frac54}y^\varepsilon\|_{L^2}\\
&\leq z^{-1}
\|\Lambda^{s-1}(y^\varepsilon\cdot\nabla v^\varepsilon)\|_{L^2}
\|\Lambda^{s+\frac54}y^\varepsilon\|_{L^2}\\
&\leq Cz^{-1}\|\Lambda^{s+\frac54}y^\varepsilon\|_{L^2}
\left(
\|\Lambda^{s-1}y^\varepsilon\|_{L^6}\|\nabla v^\varepsilon\|_{L^3}
+\|y^\varepsilon\|_{L^6}\|\Lambda^s v^\varepsilon\|_{L^3}
\right)\\
&\leq Cz^{-1}\|\Lambda^{s+\frac54}y^\varepsilon\|_{L^2}
\|\Lambda^s y^\varepsilon\|_{L^2}\|\Lambda^{s+1}v^\varepsilon\|_{L^2}\\
&\leq\frac18\|\Lambda^{s+\frac54}y^\varepsilon\|_{L^2}^2
+Cz^{-2}\|\Lambda^{s+1}v^\varepsilon\|_{L^2}^2
\|\Lambda^s y^\varepsilon\|_{L^2}^2,\\[6pt]
z^{-1}|b(u,y^\varepsilon,\Lambda^{2s}y^\varepsilon)|
&\leq z^{-1}
\|\Lambda^{s-\frac54}(u\cdot\nabla y^\varepsilon)\|_{L^2}
\|\Lambda^{s+\frac54}y^\varepsilon\|_{L^2}\\
&\leq z^{-1}
\|\Lambda^{s-1}(u\cdot\nabla y^\varepsilon)\|_{L^2}
\|\Lambda^{s+\frac54}y^\varepsilon\|_{L^2}\\
&\leq Cz^{-1}\|\Lambda^{s+\frac54}y^\varepsilon\|_{L^2}
\left(
\|\Lambda^{s-1}u\|_{L^\infty}\|\nabla y^\varepsilon\|_{L^2}
+\|u\|_{L^\infty}\|\Lambda^s y^\varepsilon\|_{L^2}
\right)\\
&\leq Cz^{-1}\|\Lambda^{s+\frac54}y^\varepsilon\|_{L^2}
\|\Lambda^{s+1}u\|_{L^2}\|\Lambda^s y^\varepsilon\|_{L^2}\\
&\leq\frac18\|\Lambda^{s+\frac54}y^\varepsilon\|_{L^2}^2
+Cz^{-2}\|\Lambda^{s+1}u\|_{L^2}^2
\|\Lambda^s y^\varepsilon\|_{L^2}^2,\\[6pt]
|1-z^{-1}||b(u,u,\Lambda^{2s}y^\varepsilon)|
&\leq |1-z^{-1}|
\|\Lambda^{s-\frac54}(u\cdot\nabla u)\|_{L^2}
\|\Lambda^{s+\frac54}y^\varepsilon\|_{L^2}\\
&\leq |1-z^{-1}|
\|\Lambda^{s-1}(u\cdot\nabla u)\|_{L^2}
\|\Lambda^{s+\frac54}y^\varepsilon\|_{L^2}\\
&\leq C|1-z^{-1}|\|\Lambda^{s+\frac54}y^\varepsilon\|_{L^2}
\left(
\|\Lambda^{s-1}u\|_{L^6}\|\nabla u\|_{L^3}
+\|u\|_{L^6}\|\Lambda^s u\|_{L^3}
\right)\\
&\leq C|1-z^{-1}|\|\Lambda^{s+\frac54}y^\varepsilon\|_{L^2}
\|\Lambda^s u\|_{L^2}\|\Lambda^{s+1}u\|_{L^2}\\
&\leq\frac18\|\Lambda^{s+\frac54}y^\varepsilon\|_{L^2}^2
+C|1-z^{-1}|^2\|\Lambda^s u\|_{L^2}^2
\|\Lambda^{s+1}u\|_{L^2}^2.
\end{align*}

By H\"older's inequality, elliptic regularity,
Sobolev embedding and Young's inequality,
we also have
\begin{align*}
&z\left|\int_{\mathbb T^3}
(q^\varepsilon\nabla\Phi^\varepsilon+\rho\nabla\psi^\varepsilon)
\cdot\Lambda^{2s}y^\varepsilon\,dx\right|\\
&\leq z\|\Lambda^{s+\frac54}y^\varepsilon\|_{L^2}
\left(
\|\Lambda^{s-\frac54}(q^\varepsilon\nabla\Phi^\varepsilon)\|_{L^2}
+\|\Lambda^{s-\frac54}(\rho\nabla\psi^\varepsilon)\|_{L^2}
\right)\\
&\leq Cz\|\Lambda^{s+\frac54}y^\varepsilon\|_{L^2}
\Big(
\|\Lambda^s q^\varepsilon\|_{L^2}\|\nabla\Phi^\varepsilon\|_{L^\infty}
+\|q^\varepsilon\|_{L^3}\|\Lambda^s\nabla\Phi^\varepsilon\|_{L^6}\\
&\qquad+
\|\Lambda^s\rho\|_{L^2}\|\nabla\psi^\varepsilon\|_{L^\infty}
+\|\rho\|_{L^3}\|\Lambda^s\nabla\psi^\varepsilon\|_{L^6}
\Big)\\
&\leq Cz\|\Lambda^{s+\frac54}y^\varepsilon\|_{L^2}
\|\Lambda^s q^\varepsilon\|_{L^2}
\left(\|\Lambda^s\rho^\varepsilon\|_{L^2}
+\|\Lambda^s\rho\|_{L^2}\right)\\
&\leq\frac18\|\Lambda^{s+\frac54}y^\varepsilon\|_{L^2}^2
+Cz^2\left(\|\Lambda^s\rho^\varepsilon\|_{L^2}^2
+\|\Lambda^s\rho\|_{L^2}^2\right)
\|\Lambda^s q^\varepsilon\|_{L^2}^2,\\[6pt]
&|1-z|\left|\int_{\mathbb T^3}
\rho\nabla\Phi\cdot\Lambda^{2s}y^\varepsilon\,dx\right|\\
&\leq |1-z|\|\Lambda^{s-\frac54}(\rho\nabla\Phi)\|_{L^2}
\|\Lambda^{s+\frac54}y^\varepsilon\|_{L^2}\\
&\leq C|1-z|\|\Lambda^{s+\frac54}y^\varepsilon\|_{L^2}
\left(
\|\Lambda^s\rho\|_{L^2}\|\nabla\Phi\|_{L^\infty}
+\|\rho\|_{L^3}\|\Lambda^s\nabla\Phi\|_{L^6}
\right)\\
&\leq C|1-z|\|\Lambda^s\rho\|_{L^2}^2
\|\Lambda^{s+\frac54}y^\varepsilon\|_{L^2}\\
&\leq\frac18\|\Lambda^{s+\frac54}y^\varepsilon\|_{L^2}^2
+C|1-z|^2\|\Lambda^s\rho\|_{L^2}^4.
\end{align*}

Finally,
\begin{align*}
|z-1|\left|\int_{\mathbb T^3}f\cdot\Lambda^{2s}y^\varepsilon\,dx\right|
&\leq |z-1|\|\Lambda^{s-\frac54}f\|_{L^2}
\|\Lambda^{s+\frac54}y^\varepsilon\|_{L^2}\\
&\leq\frac18\|\Lambda^{s+\frac54}y^\varepsilon\|_{L^2}^2
+C|z-1|^2\|\Lambda^{s-\frac54}f\|_{L^2}^2.
\end{align*}

Substituting the above estimates into \eqref{eq:usc-energy},
we obtain
\begin{equation}\label{eq:usc-velocity}
\begin{aligned}
&\frac{d}{dt}\|\Lambda^s y^\varepsilon\|_{L^2}^2
+\frac12\|\Lambda^{s+\frac54}y^\varepsilon\|_{L^2}^2\\
&\leq Cz^{-2}\left(
\|\Lambda^{s+1}v^\varepsilon\|_{L^2}^2
+\|\Lambda^{s+1}u\|_{L^2}^2
\right)\|\Lambda^s y^\varepsilon\|_{L^2}^2\\
&\quad+Cz^2\left(
\|\Lambda^s\rho^\varepsilon\|_{L^2}^2
+\|\Lambda^s\rho\|_{L^2}^2
\right)\|\Lambda^s q^\varepsilon\|_{L^2}^2\\
&\quad+C|1-z^{-1}|^2
\|\Lambda^s u\|_{L^2}^2\|\Lambda^{s+1}u\|_{L^2}^2
+C|1-z|^2\left(
\|\Lambda^s\rho\|_{L^2}^4
+\|\Lambda^{s-\frac54}f\|_{L^2}^2
\right).
\end{aligned}
\end{equation}

Next, taking the inner products of the second and third
equations in \eqref{sys:difference} with
$\Lambda^{2s}q^\varepsilon$ and $\Lambda^{2s}r^\varepsilon$,
respectively, and adding them up, we obtain
\begin{equation}\label{eq:usc-concentration}
\begin{aligned}
&\frac12\frac{d}{dt}
\left(
\|\Lambda^s q^\varepsilon\|_{L^2}^2
+\|\Lambda^s r^\varepsilon\|_{L^2}^2
\right)+\|\Lambda^{s+1}q^\varepsilon\|_{L^2}^2
+\|\Lambda^{s+1}r^\varepsilon\|_{L^2}^2\\
&=-z^{-1}\int_{\mathbb T^3}
(v^\varepsilon\cdot\nabla q^\varepsilon+y^\varepsilon\cdot\nabla\rho)
\Lambda^{2s}q^\varepsilon\,dx
+(1-z^{-1})\int_{\mathbb T^3}
(u\cdot\nabla\rho)\Lambda^{2s}q^\varepsilon\,dx\\
&\quad+\int_{\mathbb T^3}
\nabla\cdot(r^\varepsilon\nabla\Phi^\varepsilon+\sigma\nabla\psi^\varepsilon)
\Lambda^{2s}q^\varepsilon\,dx
-z^{-1}\int_{\mathbb T^3}
(v^\varepsilon\cdot\nabla r^\varepsilon+y^\varepsilon\cdot\nabla\sigma)
\Lambda^{2s}r^\varepsilon\,dx\\
&\quad+(1-z^{-1})\int_{\mathbb T^3}
(u\cdot\nabla\sigma)\Lambda^{2s}r^\varepsilon\,dx
+\int_{\mathbb T^3}
\nabla\cdot(q^\varepsilon\nabla\Phi^\varepsilon+\rho\nabla\psi^\varepsilon)
\Lambda^{2s}r^\varepsilon\,dx.
\end{aligned}
\end{equation}

Applying the same methods used above, we have
\begin{align*}
&z^{-1}\left|\int_{\mathbb T^3}
(v^\varepsilon\cdot\nabla q^\varepsilon+y^\varepsilon\cdot\nabla\rho)
\Lambda^{2s}q^\varepsilon\,dx\right|\\
&\leq z^{-1}\|\Lambda^{s+1}q^\varepsilon\|_{L^2}
\Big(
\|\Lambda^{s-1}(v^\varepsilon\cdot\nabla q^\varepsilon)\|_{L^2}
+\|\Lambda^{s-1}(y^\varepsilon\cdot\nabla\rho)\|_{L^2}
\Big)\\
&\leq Cz^{-1}\|\Lambda^{s+1}q^\varepsilon\|_{L^2}
\Big(
\|\Lambda^{s-1}v^\varepsilon\|_{L^\infty}\|\nabla q^\varepsilon\|_{L^2}
+\|v^\varepsilon\|_{L^\infty}\|\Lambda^s q^\varepsilon\|_{L^2}\\
&\qquad+\|\Lambda^{s-1}y^\varepsilon\|_{L^6}\|\nabla\rho\|_{L^3}
+\|y^\varepsilon\|_{L^6}\|\Lambda^s\rho\|_{L^3}
\Big)\\
&\leq Cz^{-1}\|\Lambda^{s+1}q^\varepsilon\|_{L^2}
\left(
\|\Lambda^{s+1}v^\varepsilon\|_{L^2}\|\Lambda^s q^\varepsilon\|_{L^2}
+\|\Lambda^s y^\varepsilon\|_{L^2}\|\Lambda^{s+1}\rho\|_{L^2}
\right)\\
&\leq\frac18\|\Lambda^{s+1}q^\varepsilon\|_{L^2}^2
+Cz^{-2}\|\Lambda^{s+1}v^\varepsilon\|_{L^2}^2
\|\Lambda^s q^\varepsilon\|_{L^2}^2
+Cz^{-2}\|\Lambda^{s+1}\rho\|_{L^2}^2
\|\Lambda^s y^\varepsilon\|_{L^2}^2,\\[6pt]
&|1-z^{-1}|\left|\int_{\mathbb T^3}
(u\cdot\nabla\rho)\Lambda^{2s}q^\varepsilon\,dx\right|\\
&\leq |1-z^{-1}|\|\Lambda^{s+1}q^\varepsilon\|_{L^2}
\|\Lambda^{s-1}(u\cdot\nabla\rho)\|_{L^2}\\
&\leq C|1-z^{-1}|\|\Lambda^{s+1}q^\varepsilon\|_{L^2}
\left(
\|\Lambda^{s-1}u\|_{L^\infty}\|\nabla\rho\|_{L^2}
+\|u\|_{L^\infty}\|\Lambda^s\rho\|_{L^2}
\right)\\
&\leq C|1-z^{-1}|\|\Lambda^{s+1}q^\varepsilon\|_{L^2}
\|\Lambda^{s+1}u\|_{L^2}\|\Lambda^s\rho\|_{L^2}\\
&\leq\frac18\|\Lambda^{s+1}q^\varepsilon\|_{L^2}^2
+C|1-z^{-1}|^2\|\Lambda^{s+1}u\|_{L^2}^2
\|\Lambda^s\rho\|_{L^2}^2.
\end{align*}

By elliptic regularity, Sobolev embedding
and Young's inequality, we also obtain
\begin{align*}
&\left|\int_{\mathbb T^3}
\nabla\cdot(r^\varepsilon\nabla\Phi^\varepsilon+\sigma\nabla\psi^\varepsilon)
\Lambda^{2s}q^\varepsilon\,dx\right|\\
&\leq\|\Lambda^{s+1}q^\varepsilon\|_{L^2}
\left(
\|\Lambda^s(r^\varepsilon\nabla\Phi^\varepsilon)\|_{L^2}
+\|\Lambda^s(\sigma\nabla\psi^\varepsilon)\|_{L^2}
\right)\\
&\leq C\|\Lambda^{s+1}q^\varepsilon\|_{L^2}
\Big(
\|\Lambda^s r^\varepsilon\|_{L^2}\|\nabla\Phi^\varepsilon\|_{L^\infty}
+\|r^\varepsilon\|_{L^3}\|\Lambda^s\nabla\Phi^\varepsilon\|_{L^6}\\
&\qquad+
\|\Lambda^s\sigma\|_{L^2}\|\nabla\psi^\varepsilon\|_{L^\infty}
+\|\sigma\|_{L^3}\|\Lambda^s\nabla\psi^\varepsilon\|_{L^6}
\Big)\\
&\leq C\|\Lambda^{s+1}q^\varepsilon\|_{L^2}
\left(
\|\Lambda^s r^\varepsilon\|_{L^2}\|\Lambda^s\rho^\varepsilon\|_{L^2}
+(\|\Lambda^s\sigma\|_{L^2}+|\overline{\sigma}|)
\|\Lambda^s q^\varepsilon\|_{L^2}
\right)\\
&\leq\frac14\|\Lambda^{s+1}q^\varepsilon\|_{L^2}^2
+C\|\Lambda^s\rho^\varepsilon\|_{L^2}^2
\|\Lambda^s r^\varepsilon\|_{L^2}^2
+C\left(\|\Lambda^s\sigma\|_{L^2}^2+|\overline{\sigma}|^2\right)
\|\Lambda^s q^\varepsilon\|_{L^2}^2.
\end{align*}

Similarly, noting that the spatial mean of $\sigma$
does not contribute to its transport term, we have
\begin{align*}
&z^{-1}\left|\int_{\mathbb T^3}
(v^\varepsilon\cdot\nabla r^\varepsilon+y^\varepsilon\cdot\nabla\sigma)
\Lambda^{2s}r^\varepsilon\,dx\right|\\
&\leq z^{-1}\|\Lambda^{s+1}r^\varepsilon\|_{L^2}
\Big(
\|\Lambda^{s-1}(v^\varepsilon\cdot\nabla r^\varepsilon)\|_{L^2}
+\|\Lambda^{s-1}(y^\varepsilon\cdot\nabla\sigma)\|_{L^2}
\Big)\\
&\leq Cz^{-1}\|\Lambda^{s+1}r^\varepsilon\|_{L^2}
\Big(
\|\Lambda^{s-1}v^\varepsilon\|_{L^\infty}\|\nabla r^\varepsilon\|_{L^2}
+\|v^\varepsilon\|_{L^\infty}\|\Lambda^s r^\varepsilon\|_{L^2}\\
&\qquad+
\|\Lambda^{s-1}y^\varepsilon\|_{L^6}\|\nabla\sigma\|_{L^3}
+\|y^\varepsilon\|_{L^6}\|\Lambda^s\sigma\|_{L^3}
\Big)\\
&\leq Cz^{-1}\|\Lambda^{s+1}r^\varepsilon\|_{L^2}
\left(
\|\Lambda^{s+1}v^\varepsilon\|_{L^2}\|\Lambda^s r^\varepsilon\|_{L^2}
+\|\Lambda^s y^\varepsilon\|_{L^2}\|\Lambda^{s+1}\sigma\|_{L^2}
\right)\\
&\leq\frac18\|\Lambda^{s+1}r^\varepsilon\|_{L^2}^2
+Cz^{-2}\|\Lambda^{s+1}v^\varepsilon\|_{L^2}^2
\|\Lambda^s r^\varepsilon\|_{L^2}^2
+Cz^{-2}\|\Lambda^{s+1}\sigma\|_{L^2}^2
\|\Lambda^s y^\varepsilon\|_{L^2}^2,\\[6pt]
&|1-z^{-1}|\left|\int_{\mathbb T^3}
(u\cdot\nabla\sigma)\Lambda^{2s}r^\varepsilon\,dx\right|\\
&\leq |1-z^{-1}|\|\Lambda^{s+1}r^\varepsilon\|_{L^2}
\|\Lambda^{s-1}(u\cdot\nabla\sigma)\|_{L^2}\\
&\leq C|1-z^{-1}|\|\Lambda^{s+1}r^\varepsilon\|_{L^2}
\left(
\|\Lambda^{s-1}u\|_{L^\infty}\|\nabla\sigma\|_{L^2}
+\|u\|_{L^\infty}\|\Lambda^s\sigma\|_{L^2}
\right)\\
&\leq C|1-z^{-1}|\|\Lambda^{s+1}r^\varepsilon\|_{L^2}
\|\Lambda^{s+1}u\|_{L^2}\|\Lambda^s\sigma\|_{L^2}\\
&\leq\frac18\|\Lambda^{s+1}r^\varepsilon\|_{L^2}^2
+C|1-z^{-1}|^2\|\Lambda^{s+1}u\|_{L^2}^2
\|\Lambda^s\sigma\|_{L^2}^2.
\end{align*}

Finally, we obtain
\begin{align*}
&\left|\int_{\mathbb T^3}
\nabla\cdot(q^\varepsilon\nabla\Phi^\varepsilon+\rho\nabla\psi^\varepsilon)
\Lambda^{2s}r^\varepsilon\,dx\right|\\
&\leq\|\Lambda^{s+1}r^\varepsilon\|_{L^2}
\left(
\|\Lambda^s(q^\varepsilon\nabla\Phi^\varepsilon)\|_{L^2}
+\|\Lambda^s(\rho\nabla\psi^\varepsilon)\|_{L^2}
\right)\\
&\leq C\|\Lambda^{s+1}r^\varepsilon\|_{L^2}
\Big(
\|\Lambda^s q^\varepsilon\|_{L^2}\|\nabla\Phi^\varepsilon\|_{L^\infty}
+\|q^\varepsilon\|_{L^3}\|\Lambda^s\nabla\Phi^\varepsilon\|_{L^6}\\
&\qquad+
\|\Lambda^s\rho\|_{L^2}\|\nabla\psi^\varepsilon\|_{L^\infty}
+\|\rho\|_{L^3}\|\Lambda^s\nabla\psi^\varepsilon\|_{L^6}
\Big)\\
&\leq C\|\Lambda^{s+1}r^\varepsilon\|_{L^2}
\|\Lambda^s q^\varepsilon\|_{L^2}
\left(
\|\Lambda^s\rho^\varepsilon\|_{L^2}
+\|\Lambda^s\rho\|_{L^2}
\right)\\
&\leq\frac14\|\Lambda^{s+1}r^\varepsilon\|_{L^2}^2
+C\left(
\|\Lambda^s\rho^\varepsilon\|_{L^2}^2
+\|\Lambda^s\rho\|_{L^2}^2
\right)\|\Lambda^s q^\varepsilon\|_{L^2}^2.
\end{align*}

Substituting the above estimates into
\eqref{eq:usc-concentration}, we obtain
\begin{equation}\label{eq:usc-concentration-estimate}
\begin{aligned}
&\frac{d}{dt}
\left(
\|\Lambda^s q^\varepsilon\|_{L^2}^2
+\|\Lambda^s r^\varepsilon\|_{L^2}^2
\right)
+\|\Lambda^{s+1}q^\varepsilon\|_{L^2}^2
+\|\Lambda^{s+1}r^\varepsilon\|_{L^2}^2\\
&\leq Cz^{-2}\|\Lambda^{s+1}v^\varepsilon\|_{L^2}^2
\left(
\|\Lambda^s q^\varepsilon\|_{L^2}^2
+\|\Lambda^s r^\varepsilon\|_{L^2}^2
\right)\\
&\quad+Cz^{-2}
\left(
\|\Lambda^{s+1}\rho\|_{L^2}^2
+\|\Lambda^{s+1}\sigma\|_{L^2}^2
\right)\|\Lambda^s y^\varepsilon\|_{L^2}^2\\
&\quad+C\left(
\|\Lambda^s\rho^\varepsilon\|_{L^2}^2
+\|\Lambda^s\rho\|_{L^2}^2
+\|\Lambda^s\sigma\|_{L^2}^2
+|\overline{\sigma}|^2
\right)
\left(
\|\Lambda^s q^\varepsilon\|_{L^2}^2
+\|\Lambda^s r^\varepsilon\|_{L^2}^2
\right)\\
&\quad+C|1-z^{-1}|^2\|\Lambda^{s+1}u\|_{L^2}^2
\left(
\|\Lambda^s\rho\|_{L^2}^2
+\|\Lambda^s\sigma\|_{L^2}^2
\right).
\end{aligned}
\end{equation}

Let
\[
Y^\varepsilon(t)=\|\Lambda^s y^\varepsilon(t)\|_{L^2}^2
+\|\Lambda^s q^\varepsilon(t)\|_{L^2}^2
+\|\Lambda^s r^\varepsilon(t)\|_{L^2}^2.
\]
Combining \eqref{eq:usc-velocity} and
\eqref{eq:usc-concentration-estimate}, we derive
\begin{equation}\label{eq:usc-gronwall}
\begin{aligned}
&\frac{d}{dt}Y^\varepsilon(t)
+\frac12\|\Lambda^{s+\frac54}y^\varepsilon\|_{L^2}^2
+\|\Lambda^{s+1}q^\varepsilon\|_{L^2}^2
+\|\Lambda^{s+1}r^\varepsilon\|_{L^2}^2\\
&\leq W_3(t)Y^\varepsilon(t)+W_4(t),
\end{aligned}
\end{equation}
where
\begin{align*}
W_3(t)
&=Cz^{-2}(t,\omega)
\left(
\|\Lambda^{s+1}v^\varepsilon(t)\|_{L^2}^2
+\|\Lambda^{s+1}u(t)\|_{L^2}^2
+\|\Lambda^{s+1}\rho(t)\|_{L^2}^2
+\|\Lambda^{s+1}\sigma(t)\|_{L^2}^2
\right)\\
&\quad+C(1+z^2(t,\omega))
\left(
\|\Lambda^s\rho^\varepsilon(t)\|_{L^2}^2
+\|\Lambda^s\rho(t)\|_{L^2}^2
+\|\Lambda^s\sigma(t)\|_{L^2}^2
+|\overline{\sigma}|^2
\right),
\end{align*}
and
\begin{align*}
W_4(t)
&=C|1-z^{-1}(t,\omega)|^2
\|\Lambda^{s+1}u(t)\|_{L^2}^2
\left(
\|\Lambda^s u(t)\|_{L^2}^2
+\|\Lambda^s\rho(t)\|_{L^2}^2
+\|\Lambda^s\sigma(t)\|_{L^2}^2
\right)\\
&\quad+C|1-z(t,\omega)|^2
\left(
\|\Lambda^s\rho(t)\|_{L^2}^4
+\|\Lambda^{s-\frac54}f\|_{L^2}^2
\right).
\end{align*}

Applying Gronwall's inequality on $[0,t]$, we have
\begin{equation}\label{eq:usc-gronwall-result}
Y^\varepsilon(t)
\leq
\left[Y^\varepsilon(0)+\int_0^tW_4(r)\,dr\right]
\exp\left(\int_0^tW_3(r)\,dr\right).
\end{equation}

Next, we show that the integrals of $W_3$ and $W_4$
are uniformly bounded and vanish appropriately
as $\varepsilon\to0$, respectively.

For any fixed $T>0$ and $\omega\in\Omega$, define
\[
M_T(\omega)=\sup_{0\leq t\leq T}|w(t,\omega)|.
\]
Since $w(t,\omega)$ is continuous on $[0,T]$,
we have $M_T(\omega)<\infty$.

Recalling that
\[
z(t,\omega)=e^{-\varepsilon w(t,\omega)},\qquad
z^{-1}(t,\omega)=e^{\varepsilon w(t,\omega)},
\]
we obtain, for $0<\varepsilon\leq1$,
\[
z^2(t,\omega)\leq e^{2M_T(\omega)},\qquad
z^{-2}(t,\omega)\leq e^{2M_T(\omega)}.
\]

Since the initial data converge,
there exists $\varepsilon_0\in(0,1]$ such that
the initial data are uniformly bounded for
$0<\varepsilon\leq\varepsilon_0$.

Applying the preceding energy inequalities on $[0,T]$,
we first obtain the uniform $L^2$ bounds and the
corresponding dissipative estimates. Then, applying
Gronwall's inequality to \eqref{eq:4.2.1-1} and
\eqref{eq:H1-concentration} with initial time zero,
we obtain the uniform $H^1$ bounds and the corresponding
time-integrated dissipative estimates.

For $1<s\leq2$, the lower-order terms appearing in
\eqref{eq:6.1.1:2} and \eqref{eq:6.1.3} are controlled
by the preceding $H^1$ estimates. Applying Gronwall's
inequality successively to these inequalities, and
proceeding inductively for $s>2$, we obtain
\begin{align*}
&\sup_{0<\varepsilon\leq\varepsilon_0}
\Bigg[
\sup_{0\leq t\leq T}
\left(
\|\Lambda^s v^\varepsilon(t)\|_{L^2}^2
+\|\Lambda^s\rho^\varepsilon(t)\|_{L^2}^2
+\|\Lambda^s\sigma^\varepsilon(t)\|_{L^2}^2
\right)\\
&\qquad+\int_0^T
\left(
\|\Lambda^{s+\frac54}v^\varepsilon(r)\|_{L^2}^2
+\|\Lambda^{s+1}\rho^\varepsilon(r)\|_{L^2}^2
+\|\Lambda^{s+1}\sigma^\varepsilon(r)\|_{L^2}^2
\right)dr
\Bigg]
\leq C_{T,\omega},
\end{align*}
where $C_{T,\omega}$ is independent of $\varepsilon$.
The corresponding estimates for the deterministic
solution follow by setting $z\equiv1$.

Consequently,
\begin{align*}
\int_0^T W_3(r)\,dr
&\leq Ce^{2M_T(\omega)}
\int_0^T
\left(
\|\Lambda^{s+1}v^\varepsilon(r)\|_{L^2}^2
+\|\Lambda^{s+1}u(r)\|_{L^2}^2
\right)dr\\
&\quad+Ce^{2M_T(\omega)}
\int_0^T
\left(
\|\Lambda^{s+1}\rho(r)\|_{L^2}^2
+\|\Lambda^{s+1}\sigma(r)\|_{L^2}^2
\right)dr\\
&\quad+C(1+e^{2M_T(\omega)})
\int_0^T
\left(
\|\Lambda^s\rho^\varepsilon(r)\|_{L^2}^2
+\|\Lambda^s\rho(r)\|_{L^2}^2
+\|\Lambda^s\sigma(r)\|_{L^2}^2
+|\overline{\sigma}|^2
\right)dr\\
&\leq C_{T,\omega}<\infty.
\end{align*}

Thus,
\begin{equation}\label{eq:usc-W1-bound}
\sup_{0<\varepsilon\leq\varepsilon_0}
\int_0^T W_3(r)\,dr\leq C_{T,\omega}.
\end{equation}

On the other hand, by the mean value theorem,
\begin{align*}
|1-z(t,\omega)|
&=|1-e^{-\varepsilon w(t,\omega)}|
\leq\varepsilon|w(t,\omega)|e^{\varepsilon|w(t,\omega)|}\\
&\leq\varepsilon M_T(\omega)e^{M_T(\omega)},\\
|1-z^{-1}(t,\omega)|
&=|1-e^{\varepsilon w(t,\omega)}|
\leq\varepsilon|w(t,\omega)|e^{\varepsilon|w(t,\omega)|}\\
&\leq\varepsilon M_T(\omega)e^{M_T(\omega)}.
\end{align*}

Therefore,
\begin{align*}
\int_0^T W_4(r)\,dr
&\leq C\varepsilon^2M_T^2(\omega)e^{2M_T(\omega)}
\Bigg[
\sup_{r\in[0,T]}
\left(
\|\Lambda^s u(r)\|_{L^2}^2
+\|\Lambda^s\rho(r)\|_{L^2}^2
+\|\Lambda^s\sigma(r)\|_{L^2}^2
\right)\\
&\qquad\times\int_0^T\|\Lambda^{s+1}u(r)\|_{L^2}^2\,dr
+T\sup_{r\in[0,T]}\|\Lambda^s\rho(r)\|_{L^2}^4
+T\|\Lambda^{s-\frac54}f\|_{L^2}^2
\Bigg]\\
&\leq C_{T,\omega}\varepsilon^2.
\end{align*}

Hence,
\begin{equation}\label{eq:usc-W2-limit}
\lim_{\varepsilon\to0}\int_0^T W_4(r)\,dr=0.
\end{equation}

By the convergence of the initial data, we have
\[
\lim_{\varepsilon\to0}Y^\varepsilon(0)=0.
\]
Consequently,
\[
\lim_{\varepsilon\to0}\sup_{0\leq t\leq T}Y^\varepsilon(t)
\leq\lim_{\varepsilon\to0}
C_{T,\omega}\left(Y^\varepsilon(0)+\varepsilon^2\right)=0.
\]

This completes the proof.
\end{proof}

\begin{theorem}\label{thm:6.3}
For $0<\varepsilon\leq1$, let $\mathcal A$ be the
global attractor of the deterministic system obtained from
\eqref{eq:rp-system} by setting $z\equiv1$, and
$\mathcal A_\varepsilon(\omega)$ be the random attractor
of the corresponding random dynamical system.
Then, for almost every $\omega\in\Omega$,
\[
\lim_{\varepsilon\to0}
\operatorname{dist}_{X_s}
\bigl(\mathcal A_\varepsilon(\omega),\mathcal A\bigr)=0,
\]
where $X_s=(H\cap H^s)\times H^s\times H^s$,
and both attractors are considered on the same invariant
phase space of nonnegative ionic concentrations
with prescribed masses.
\end{theorem}

\begin{proof}
Let $\mathcal X_s$ denote the closed invariant phase space
in $X_s$ corresponding to nonnegative ionic concentrations
with prescribed masses.

By Theorem \ref{thm:6.2}, for any sequences
$\varepsilon_n\to0$ and $x_n\to x$ in $\mathcal X_s$,
we have
\[
\lim_{n\to\infty}
\|S_{\varepsilon_n}(t,\omega)x_n-S(t)x\|_{X_s}=0,
\qquad t\geq0,
\]
where $S_\varepsilon(t,\omega)$ and $S(t)$ denote
the random dynamical system and the deterministic
semigroup, respectively.
Here, the convergence of the velocity component
in the original stochastic system follows from
\[
\|\Lambda^s(z^{-1}v^\varepsilon-u)\|_{L^2}
\leq z^{-1}\|\Lambda^s(v^\varepsilon-u)\|_{L^2}
+|z^{-1}-1|\|\Lambda^s u\|_{L^2}.
\]
Thus, condition (1) of Theorem \ref{thm:6.1} is satisfied.

Define $K_\varepsilon(\omega)$ as follows:
\[
K_\varepsilon(\omega)
=\left\{
x\in\mathcal X_s:
\|x\|_{X_s}^2\leq M_\varepsilon(\omega)
\right\},
\]
where
\[
M_\varepsilon(\omega)
=C\left(
I_7^\varepsilon(\omega)+I_8^\varepsilon(\omega)
+|\overline{\sigma}|^2
\right).
\]
Since the spatial means of the ionic concentrations
are conserved, by Poincar\'e's inequality and
Lemma \ref{lem:6.1}, $K_\varepsilon(\omega)$ is a closed
random absorbing set in $\mathcal X_s$.

Recalling that $z(t,\omega)=e^{-\varepsilon w(t,\omega)}$,
for any fixed $p\in\mathbb R$ and $L>0$, we have
\[
\sup_{0<\varepsilon\leq1}
\sup_{t\in[-L,0]}z^p(t,\omega)
\leq
\exp\left(
|p|\sup_{t\in[-L,0]}|w(t,\omega)|
\right)<\infty.
\]
Moreover,
\[
\lim_{\varepsilon\to0}
\sup_{t\in[-L,0]}|z^p(t,\omega)-1|=0.
\]

Since $w(t,\omega)/t\to0$ as $t\to-\infty$,
for any $a>0$, we have
\[
z^p(t,\omega)e^{at}
\leq e^{|p||w(t,\omega)|+at},
\qquad t\leq0,
\]
where the right-hand side is integrable on $(-\infty,0]$.
Consequently, by the dominated convergence theorem,
\[
\lim_{\varepsilon\to0}
\int_{-\infty}^0z^p(t,\omega)e^{at}\,dt
=\int_{-\infty}^0e^{at}\,dt=\frac1a.
\]

By the preceding estimates and the recursive definitions
of the absorbing radii, the lower-order absorbing bounds
and the higher-order bounds $I_7^\varepsilon(\omega)$
and $I_8^\varepsilon(\omega)$ have deterministic upper
limits as $\varepsilon\to0$. Therefore,
\[
\limsup_{\varepsilon\to0}
\|K_\varepsilon(\omega)\|_{X_s}^2
\leq\limsup_{\varepsilon\to0}M_\varepsilon(\omega)
\leq C_s,
\]
where $C_s$ is a deterministic positive constant.
Thus, condition (2) of Theorem \ref{thm:6.1},
concerning the absorbing radii, is satisfied.

Next, let $X_{s+1}=(H\cap H^{s+1})\times H^{s+1}\times H^{s+1}$.
By Lemma \ref{lem:Hsplus1}, define
\[
E_\varepsilon(\omega)
=\left\{
x\in\mathcal X_s\cap X_{s+1}:
\|x\|_{X_{s+1}}^2\leq N_\varepsilon(\omega)
\right\},
\]
where
\[
N_\varepsilon(\omega)
=C\left(I_9^\varepsilon(\omega)+|\overline{\sigma}|^2\right).
\]

Since $E_\varepsilon(\omega)$ is a closed random
absorbing set in $\mathcal X_s$, by the construction
of the random attractor, we obtain
\[
\bigcup_{0<\varepsilon\leq1}
\mathcal A_\varepsilon(\omega)
\subseteq
\bigcup_{0<\varepsilon\leq1}
E_\varepsilon(\omega).
\]

By the preceding uniform estimates and the definition
of $I_9^\varepsilon(\omega)$, we have
\[
\sup_{0<\varepsilon\leq1}
N_\varepsilon(\omega)<\infty.
\]
Hence, the set
\[
\bigcup_{0<\varepsilon\leq1}
\mathcal A_\varepsilon(\omega)
\]
is bounded in $X_{s+1}$.

By the Rellich compactness theorem,
\[
X_{s+1}\hookrightarrow\hookrightarrow X_s.
\]
Therefore,
\[
\bigcup_{0<\varepsilon\leq1}
\mathcal A_\varepsilon(\omega)
\]
is precompact in $X_s$.
Since $\mathcal X_s$ is closed in $X_s$, the precompactness
also holds in $\mathcal X_s$.
Thus, condition (3) of Theorem \ref{thm:6.1} is satisfied.

Consequently, applying the upper semicontinuity criterion
in Theorem \ref{thm:6.1} on the closed invariant phase
space $\mathcal X_s$, we obtain
\[
\lim_{\varepsilon\to0}
\operatorname{dist}_{X_s}
\bigl(\mathcal A_\varepsilon(\omega),\mathcal A\bigr)=0.
\]
This completes the proof.
\end{proof}

\section*{Acknowledgment}

The authors express their gratitude to the reviewers for their comments, which helped improve the quality of this paper. This work was supported by the National Natural Science
Foundation of China (Nos. 12271293, 12501320, 12601452) and Natural Science Foundation of Shandong Province
(Nos. ZR2023MA002, ZR2024MA069) and Youth Project of Xiamen Natural Science Foundation
(No.3502Z202472025).

\section*{Conflict of interest}
The authors declare that they have no conflict of interest.

\end{document}